\documentclass{amsart}
\usepackage{amsmath,amssymb,amsthm,mathtools}
\usepackage{enumitem}
\usepackage{booktabs}
\usepackage{array}
\usepackage[letterpaper,margin=1in]{geometry}
\usepackage[colorlinks=true,linkcolor=blue,citecolor=blue]{hyperref}

\theoremstyle{plain}
\newtheorem{theorem}{Theorem}[section]
\newtheorem{proposition}[theorem]{Proposition}
\newtheorem{lemma}[theorem]{Lemma}
\newtheorem{corollary}[theorem]{Corollary}

\theoremstyle{remark}
\newtheorem{remark}[theorem]{Remark}

\numberwithin{equation}{section}

\newcommand{\R}{\mathbb R}
\newcommand{\C}{\mathbb C}

\newcommand{\N}{\mathbb N}
\newcommand{\ii}{\mathrm i}
\newcommand{\dd}{\,\mathrm d}
\newcommand{\norm}[1]{\left\|#1\right\|}
\newcommand{\abs}[1]{\left|#1\right|}
\newcommand{\inner}[2]{\left\langle #1,#2\right\rangle}
\newcommand{\Rea}{\operatorname{Re}}
\newcommand{\Ima}{\operatorname{Im}}

\newcommand{\diag}{\operatorname{diag}}

\newcommand{\Ker}{\operatorname{Ker}}

\newcommand{\sgn}{\operatorname{sgn}}
\newcommand{\vtheta}{\vartheta}
\newcommand{\Cch}{\cosh}\newcommand{\Csh}{\sinh}
\newcommand{\Ccs}{\cos}\newcommand{\Csn}{\sin}
\newcommand{\TMD}{\mathrm{TMD}}

\allowdisplaybreaks

\begin{document}

\title[Meromorphic lifting and sharp resolvent growth]{Meromorphic lifting and sharp resolvent growth for a
boundary-damped Euler--Bernoulli beam with a tip body}

\author{Jun Zhou}
\address{School of Mathematics and Statistics, Southwest University,
Chongqing 400715, People's Republic of China}
\email{jzhou@swu.edu.cn}
\thanks{This work was supported by the National Natural Science Foundation
of China (Grant No.~12671232).}

\begin{abstract}
We study the port pencil, the imaginary-axis spectrum and the lifting for a
boundary-damped Euler--Bernoulli beam carrying a rigid tip body, the
fore--aft SCOLE model of a wind-turbine tower. For the uniform beam the
imaginary-axis eigenvalues are explicit: $\ii\omega_k$ with
$\omega_k=(k\pi)^2\sqrt{EI/\rho}$ is in the spectrum exactly when
$J/\rho=\vtheta_k$, where the sequence $\vtheta_k$ decreases strictly to $0$
like $k^{-3}$ and is locally finite. This corrects an extra factor $EI$ in
the printed non-resonance condition of Fkirine and Paunonen and a spurious
factor in their printed transfer function of a tuned mass damper. For force
feedback the lifting extends meromorphically to the imaginary axis, with
simple poles cancelled by zeros of the port pencil; the product of the
lifting with the inverse pencil is bounded by $(1+\abs s)^{3/2}$, an order
attained along a sequence of frequencies. Within this factorisation the
coercivity factor $\eta^{-1}$ of the resolvent estimate of Fkirine and
Paunonen cannot be cancelled by the passive part, and only an upper bound
is proved. For a tuned mass damper the transfer function tends to a positive
constant and the $s^{3/2}$ growth disappears. A high-precision evaluation at
five consecutive zeros gives for $\norm{H(\ii s)S(\ii s)^{-1}}/s^{3/2}$ the
values $0.796$, $0.757$, $0.729$, $0.716$, $0.712$.
\end{abstract}

\maketitle
\vspace*{-7pt}

\section{Introduction}\label{sec:intro}

A monopile offshore wind turbine is a slender flexible tower clamped to the
sea bed and carrying at its top a rigid nacelle whose mass may be several
hundred tons. The nacelle has translational and rotational inertia and
interacts dynamically with the tower, so the structure is a
distributed-parameter system with dynamic boundary conditions; fore--aft and
side-to-side vibrations are the dominant loads for fatigue and power
quality. The simplest distributed model of the tower--nacelle interaction is
the NASA \emph{Spacecraft Control Laboratory Experiment} (SCOLE) system: an
Euler--Bernoulli beam clamped at one end and attached to a movable rigid
body at the other. In the fore--aft plane the tower has flexural rigidity
$EI(x)>0$ and linear density $\rho(x)>0$, the nacelle obeys Newton--Euler
equations at $x=1$, the control inputs are a force $u_1$ and a torque $u_2$,
and the measured signals are $w_t(1,t)$ and $w_{xt}(1,t)$.
Exponential stabilisation requires higher-order output feedback involving
$w_{xxt}(1,t)$ and $w_{xxxt}(1,t)$, and the usual constant-gain velocity
feedbacks do not stabilise the system exponentially
\cite{LittmanMarkus1988,Rao1995}. Strong stability is thus the natural goal,
and the question is whether a \emph{polynomial} decay rate holds.

Fkirine and Paunonen \cite{FP} analysed three linear boundary-damped
versions of this model: the fore--aft model $\Sigma_{sc}$ under static
output feedback, the model $\Sigma_{\TMD}$ with a tuned mass damper (TMD),
and a side-to-side model with a hydrostatic transmission. For each of them
they proved strong stability and the decay
\begin{equation}\label{eq:FP-rate}
E(t)=o(t^{-1})\qquad(t\to\infty)
\end{equation}
for classical solutions. The proof rests on two ingredients. One is an
abstract resolvent estimate for coupled impedance-passive systems
\cite{NPS}, which in the present setting reads
\begin{equation}\label{eq:FP-bound}
\norm{R(\ii s,A)}\ \lesssim\
\frac{\bigl(1+\norm{R(\ii s,A_0)}\bigr)
      \bigl(1+\norm{R(\ii s,A_2)}^2\bigr)}{\eta(s)},
\qquad s\in E ,
\end{equation}
where $\Rea P_2(\ii s)\ge\eta(s)I>0$ on a frequency set $E$ and
$A_0=L_1|_{\Ker(G_1+K_1)}$ is the generator of the undamped
``clamped'' boundary node. The other is the Borichev--Tomilov duality
\cite{BT}: for a bounded semigroup on a Hilbert space with
$\ii\R\subset\rho(A)$, one has $\norm{R(\ii s,A)}=O(\abs s^\alpha)$ if and
only if $\norm{T(t)z_0}=o(t^{-1/\alpha})$ for every $z_0\in D(A)$. For the
feedback models $\eta(s)^{-1}\asymp1+s^2$ while
$\norm{R(\ii s,A_0)}=O(1)$; for $\Sigma_{\TMD}$ and the hydraulic model
$\eta(s)\ge c_\varepsilon>0$ for $\abs s>\varepsilon$, and the factor
$1+s^2$ comes from $\norm{R(\ii s,A_K)}$. In both cases
$\norm{R(\ii s,A)}\lesssim1+s^2$, hence $\alpha=2$ and
\eqref{eq:FP-rate}. Finer scales of decay between the polynomial rates of
\cite{BT} and the optimal rates of \cite{FP} are described in
\cite{BattyChillTomilov2016,DebruyneSeifert2019}; general criteria for
non-uniform stability of bounded semigroups are given in \cite{BD}, and
\cite{ABHN} is a standard reference for the functional-analytic background.

\subsection*{Questions and main results}

The estimate \eqref{eq:FP-bound} is the quantitative input of the whole
argument, and three of its features are left implicit in \cite{FP}. First,
the factor $\eta(s)^{-1}$ depends only on the passive subsystem and on the
feedback channel; is it cancelled, or improved, by the boundary node?
Second, for the uniform beam the set on which $\eta(s)$ degenerates is a
set of frequencies and of parameter values, and neither is computed in
\cite{FP}. Third, the passage from the reduced port to the full resolvent
goes through a lifting of the port variable, and little is known about this
operator on the imaginary axis, where the unperturbed node has spectrum.
The answers take the following form.

\begin{enumerate}[label=(\roman*),itemsep=1pt]
\item \emph{Port pencil and the coercivity factor}
      (Section~\ref{sec:pencil}). The resolvent splits as
      $R(\lambda,A)=R_0(\lambda)+F(\lambda)S(\lambda)^{-1}E(\lambda)$ with
      $S=I+P_2P_1$ and $\Rea P_1\ge0$. If $\Rea P_2\ge\eta I>0$ then
      $\norm{S^{-1}}\le\norm{P_2}^2/\eta^2$. In the factorisation the
      damped part and the passive part cannot cancel in the real part, so
      the factor $\eta^{-1}$ of \eqref{eq:FP-bound} is structural. This is
      an upper bound only: neither here nor in \cite{FP} is a lower bound
      for $\norm{R(\ii s,A)}$ proved, nor the optimality of $\alpha=2$.
\item \emph{The imaginary-axis spectrum of the uniform beam}
      (Section~\ref{sec:spectral}). Resonance forces
      $(\rho\omega^2/EI)^{1/4}=k\pi$ with $\omega_k=(k\pi)^2\sqrt{EI/\rho}$,
      and occurs exactly when $J/\rho=\vtheta_k$. The printed
      non-resonance condition of \cite{FP} carries an extra factor $EI$,
      and the printed TMD transfer function carries a spurious factor; both
      are corrected here from the state-space model. The resonance values
      $\vtheta_k$ decrease strictly, are of order $k^{-3}$ and accumulate
      only at $0$, so on every compact parameter set the non-resonance
      condition is uniform.
\item \emph{Meromorphic lifting and sharp growth}
      (Section~\ref{sec:tasks}). For force control and non-resonant parameters the lifting $H$
      extends meromorphically to $\ii\R$. Its poles are simple, lie at the
      zeros of an explicit determinant $\Delta$, and are cancelled by zeros
      of $S$; hence $H(\ii s)S(\ii s)^{-1}$ grows at most like
      $(1+s)^{3/2}$, and this rate is attained along a sequence of zeros of
      $\Im P_1(\ii s)+s$. No two-sided polynomial bound for the lifting $H$
      itself on $\ii\R$ can hold. The $s^2$ envelope of the full resolvent
      comes from $\eta^{-1}$ and not from the lifting, so no improvement of
      $H$ alone lowers the exponent within this factorisation. For the TMD
      node the transfer function tends to a positive constant at high
      frequency, and the $s^{3/2}$ growth disappears.
\end{enumerate}

Sharpness of the exponent is checked numerically in
Section~\ref{subsec:numcheck}: the explicit formulas, evaluated in
high-precision arithmetic at five consecutive zeros of $\Im P_1(\ii s)+s$,
give $\norm{H(\ii s)S(\ii s)^{-1}}/s^{3/2}=0.796$, $0.757$,
$0.729$, $0.716$, $0.712$, decreasing towards $0.71$.

\subsection*{Attribution and relation to the literature}
\label{subsec:FPresults}

The models, the operator formulation, the estimates
\eqref{eq:FP-bound} and the rate \eqref{eq:FP-rate} are due to
\cite{FP}, within the abstract framework of \cite{NPS}. New in the
present paper are the pencil statements of
Propositions~\ref{prop:schur} and~\ref{prop:pen}, the spectrum and the two
corrections of Section~\ref{sec:spectral}, Theorems~\ref{thm:lifting-meromorphic}
and~\ref{thm:TMD-meromorphic} on the meromorphic lifting for the
force-controlled and the TMD node, and the numerical verification of
Section~\ref{subsec:numcheck}. The preprint \cite{Z} of the same author
develops a weighted resolvent-peak theory for coupled contraction
semigroups; its notions of a cap and of a peak law are used here for
comparison only. No proof below relies on \cite{Z}, and none of its
theorems is refuted. Polynomial decay for weakly coupled and indirectly
damped systems has been obtained by other methods in
\cite{RzepnickiSchnaubelt2018,BPS2019}.

\subsection*{Methodology}

Three elementary tools are used throughout. Block inversion of the coupled
generator in the energy space produces the Schur complement
$S=I+P_2P_1$ together with the boundary-node objects $H,P_1,R_1$. For
operators with positive real part we use the pointwise inequality
$\abs{\inner{Tv}{v}}\ge\Rea\inner{Tv}{v}\ge c\norm v^2$, from which the
coercivity bounds for $S^{-1}$ and $P_2^{-1}$ follow by completing the
factorisation. Finally, $(\lambda-L_1)$ is reduced to a fourth-order
ordinary differential equation with constant coefficients whose
characteristic determinant is computed explicitly; the same formulas
permit a direct high-precision numerical evaluation, which is used to check
the sharp-order asymptotics. No spectral discretisation of the beam is
involved.

\subsection*{Organisation and notation}

Section~\ref{sec:models} sets up the models, the abstract framework and the
quoted estimates; Sections~\ref{sec:pencil}--\ref{sec:tasks} prove the three
groups of results stated above; Section~\ref{sec:conclusions} collects the
conclusions and the open problems. Throughout $H^2_l(0,1)=\{f\in
H^2(0,1):f(0)=f'(0)=0\}$, $\C_+=\{\lambda\in\C:\Rea\lambda>0\}$,
$\ii\R=\{\ii s:s\in\R\}$ and $\N=\{1,2,\dots\}$. For Hilbert spaces $X,Y$
we write $\mathcal L(X,Y)$ for the bounded operators,
$R(\lambda,A)=(\lambda-A)^{-1}$ and $\sigma(A),\rho(A)$ for the spectrum
and resolvent set; $\Rea T=\tfrac12(T+T^*)$ and $\gtrsim,\lesssim,\asymp$
are used with constants independent of the free parameters.

\section{The models, the abstract framework, and the quoted results}
\label{sec:models}

\subsection{The fore-aft SCOLE model
\texorpdfstring{$\Sigma_{sc}$}{Sigma sc}}\label{subsec:sc}

The model is, for $(x,t)\in(0,1)\times[0,\infty)$,
\begin{subequations}\label{eq:sc-pde}
\begin{align}
\rho(x)w_{tt}(x,t)&=-\bigl(EIw_{xx}\bigr)_{xx}(x,t),\\
w(0,t)&=0,\qquad w_x(0,t)=0,\\
m w_{tt}(1,t)-\bigl(EIw_{xx}\bigr)_x(1,t)&=u_1(t),\\
J w_{xtt}(1,t)+EI(1)w_{xx}(1,t)&=u_2(t),
\end{align}
\end{subequations}
where $EI,\rho\in C^4([0,1])$ are strictly positive, $m>0$ is the nacelle
mass and $J>0$ its moment of inertia; the tower height is normalised to $1$.
Here and below $EI,\rho,m,J$ are the coefficients of this unit-height model;
for a tower of height $L$ with physical data $EI_{\rm phys},\rho_{\rm phys},
m_{\rm phys},J_{\rm phys}$ they equal $EI_{\rm phys}/L^3$, $\rho_{\rm phys}L$,
$m_{\rm phys}$ and $J_{\rm phys}/L^2$ respectively.
The first equation is the Euler--Bernoulli beam equation, the third and
fourth are the Newton--Euler equations of the nacelle, and $(EIw_{xx})_x(1,t)$
and $-EI(1)w_{xx}(1,t)$ are the force and torque exerted by the tower on the
nacelle. The state is
$z(t)=\bigl(w(\cdot,t),\,w_t(\cdot,t),\,w_t(1,t),\,w_{xt}(1,t)\bigr)^\top$
in the energy space $X_{sc}=H^2_l(0,1)\times L^2(0,1)\times\C^2$, where
$H^2_l(0,1)=\{f\in H^2(0,1):f(0)=f'(0)=0\}$, with
\begin{equation}\label{eq:sc-norm}
\norm{(f,g,\xi,\eta)}_{X_{sc}}^2=
\int_0^1\!\bigl[EI(x)\abs{f''(x)}^2+\rho(x)\abs{g(x)}^2\bigr]\dd x
+m\abs\xi^2+J\abs\eta^2 ,
\end{equation}
and $E_{sc}(t)=\tfrac12\norm{z(t)}_{X_{sc}}^2$. The uncontrolled operator is
\begin{equation}\label{eq:Asc}
\begin{gathered}
A_{sc}\begin{pmatrix}f\\g\\\xi\\\eta\end{pmatrix}
=\begin{pmatrix}
g\\[2pt] -\rho^{-1}(EIf'')''\\[2pt]
m^{-1}(EIf'')'(1)\\[2pt] -J^{-1}(EI f'')(1)
\end{pmatrix},\\
D(A_{sc})=\Bigl\{(f,g,\xi,\eta)^\top\in\bigl(H^4\cap H^2_l\bigr)\times
H^2_l\times\C^2:\ \xi=g(1),\ \eta=g'(1)\Bigr\}.
\end{gathered}
\end{equation}
Fkirine and Paunonen consider static output feedback $v=-y$ with $a,b>0$,
\begin{equation}\label{eq:feedback}
u_1(t)=-a\,w_t(1,t),\qquad u_2(t)=-b\,w_{xt}(1,t),
\end{equation}
which turns \eqref{eq:sc-pde} into the closed-loop system \cite[(3.8)]{FP}.
Three cases are considered: combined force and torque control ($a,b>0$,
\cite[Thm.~3.1]{FP}), torque control alone ($a=0$, \cite[Thm.~3.3]{FP}), and
force control alone ($b=0$, \cite[Thm.~3.4]{FP}). In the first two cases
$EI$ and $\rho$ may be non-uniform; condition \cite[(3.7)]{FP} then serves to
make $A_0=L_1|_{\Ker(G_1+K_1)}$ exponentially stable, which holds in
particular for constant $EI,\rho$. In the force-controlled case $EI,\rho$ are
taken constant and the corrected non-resonance condition \eqref{eq:NRcorrect}
is imposed; the printed form \eqref{eq:NRprinted} contains an extra factor
$EI$ (Section~\ref{subsec:chareq}).

\subsection{The tuned mass damper
\texorpdfstring{$\Sigma_{\TMD}$}{Sigma TMD}}\label{subsec:tmd}

A TMD with mass $m_1>0$, stiffness $k_1>0$ and damping $d_1>0$ is attached
to the nacelle; $p(t)-w(1,t)$ is the displacement of the TMD mass relative to
the nacelle. The model \cite[(3.12)]{FP} is
\begin{subequations}\label{eq:tmd-pde}
\begin{align}
\rho(x)w_{tt}&=-\bigl(EIw_{xx}\bigr)_{xx}, \qquad w(0,t)=w_x(0,t)=0,\\
m w_{tt}(1,t)-\bigl(EIw_{xx}\bigr)_x(1,t)&=
k_1\bigl[p(t)-w(1,t)\bigr]+d_1\bigl[p_t(t)-w_t(1,t)\bigr],\\
J w_{xtt}(1,t)+EI(1)w_{xx}(1,t)&=0,\\
m_1 p_{tt}(t)&=k_1\bigl[w(1,t)-p(t)\bigr]
+d_1\bigl[w_t(1,t)-p_t(t)\bigr].
\end{align}
\end{subequations}
The state is $z(t)=\bigl(w,w_t,w_t(1),w_{xt}(1),p-w(1),p_t\bigr)^\top$ in
$X_{\TMD}=H^2_l(0,1)\times L^2(0,1)\times\C^4$ with
\[
\norm{f}_{X_{\TMD}}^2=\int_0^1\!\bigl[EI\abs{f_1''}^2+\rho\abs{f_2}^2\bigr]\dd x
+m\abs{f_3}^2+J\abs{f_4}^2+k_1\abs{f_5}^2+m_1\abs{f_6}^2 .
\]
The generator has the two-passive-systems structure \eqref{eq:twosystems}
with
\begin{equation}\label{eq:tmd-ABCD}
A_2=\begin{pmatrix}0&1\\ -k_1/m_1&-d_1/m_1\end{pmatrix},\
B_2=\begin{pmatrix}1\\ -d_1/m_1\end{pmatrix},\
C_2=\begin{pmatrix}k_1&d_1\end{pmatrix},\
D_2=d_1 ,
\end{equation}
on $X_2=\C^2$ with $\norm{z}_{X_2}^2=k_1\abs{z_1}^2+m_1\abs{z_2}^2$, and
with $A_1=A_{sc}$, $B_1=(0,0,1/m,0)^\top$, $C_1=B_1^*$, $D_1=0$. Since
$\det(\lambda-A_2)=\lambda^2+(d_1/m_1)\lambda+k_1/m_1$, the Routh--Hurwitz
criterion gives $\sigma(A_2)\subset\C_-$.

\subsection{The abstract framework}\label{subsec:abstract}

Boundary nodes and impedance passive systems provide the standard framework
for PDEs with dynamic boundary conditions
\cite{Weiss1994,Staffans2005,TucsnakWeiss2009}.
Let $X_1,X_2,U$ be Hilbert spaces ($U=\C$ or $\C^2$). An
\emph{impedance passive boundary node} $(G_1,L_1,K_1)$ on $(U,X_1,U)$
satisfies $G_1,K_1\in\mathcal L(D(L_1),U)$, $L_1|_{\Ker G_1}$ generates a
$C_0$-semigroup and
\begin{equation}\label{eq:passive-node}
\Rea\inner{L_1x}{x}_{X_1}\le\Rea\inner{G_1x}{K_1x}_U,\qquad x\in D(L_1).
\end{equation}
An \emph{impedance passive linear system} $(A_2,B_2,C_2,D_2)$ on
$(U,X_2,U)$, with transfer function
$P_2(\lambda)=C_2R(\lambda,A_2)B_2+D_2$, satisfies the impedance passivity
condition $\Rea\inner{A_2x+B_2u}{x}_{X_2}\le
\Rea\inner{C_2x+D_2u}{u}_U$ for all $x\in D(A_2)$ and $u\in U$. Both notions imply
\begin{equation}\label{eq:passive-trans}
\Rea P_1(\lambda)\ge0,\qquad \Rea P_2(\lambda)\ge0\quad(\lambda\in\C_+),
\end{equation}
where $P_1(\lambda)=K_1H(\lambda)$ is the transfer function of the boundary
node \cite[Prop.~2.4(b)]{NPS}. The coupled generator of \cite[(2.3)]{FP} is
\begin{equation}\label{eq:coupled}
A=\begin{pmatrix}L_1&0\\ -B_2K_1&A_2\end{pmatrix},\qquad
D(A)=\bigl\{(x_1,x_2)\in D(L_1)\times D(A_2):\
(G_1+D_2K_1)x_1=C_2x_2\bigr\},
\end{equation}
and that of \cite[(2.4)]{FP}, used for the two-system models, is
\begin{equation}\label{eq:twosystems}
A=\begin{pmatrix}A_1-B_1D_2Q_1C_1&B_1Q_2C_2\\
-B_2Q_1C_1&A_2-B_2Q_1D_1C_2\end{pmatrix},\qquad
Q_1=(I+D_1D_2)^{-1},\quad Q_2=(I+D_2D_1)^{-1},
\end{equation}
with $D(A)=D(A_1)\times D(A_2)$. In \cite{FP} one has $D_1=0$, so $Q_1=Q_2=I$
and $A_1=A_{sc}$ is skew-adjoint with $C_1=B_1^*$.

\subsection{Quoted resolvent estimates and duality}\label{subsec:quoted}

\begin{proposition}[{\cite[Thm.~2.3]{FP}; \cite[Thm.~3.8, Rem.~3.10]{NPS}}]
\label{prop:FP23}
Let $(G_1,L_1,K_1)$ be an impedance passive boundary node and
$(A_2,B_2,C_2,D_2)$ an impedance passive linear system. Let
$A_0=L_1|_{\Ker(G_1+K_1)}$ and suppose
$E\subset\{s\in\R:\ii s\in\rho(A_0)\cap\rho(A_2)\}$ is nonempty and
$\Rea P_2(\ii s)\ge\eta(s)I>0$ on $E$. Then $A$ in \eqref{eq:coupled}
generates a contraction semigroup, $\ii E\subset\rho(A)$, and
\eqref{eq:FP-bound} holds for $s\in E$.
\end{proposition}

\begin{proposition}[{\cite[Thm.~2.4]{FP}}]\label{prop:FP24}
Let $(A_1,B_1,C_1,D_1)$ and $(A_2,B_2,C_2,D_2)$ be impedance passive linear
systems with $I+D_1D_2$ boundedly invertible, and let $K\in\mathcal L(U)$
satisfy $\Rea K\ge cI>0$. Put $A_K=A_1-B_1K(I+D_1K)^{-1}C_1$. If
$\ii E\subset\rho(A_K)\cap\rho(A_2)$ and $\Rea P_2(\ii s)\ge\eta(s)I>0$ on
$E$, then $A$ in \eqref{eq:twosystems} generates a contraction semigroup,
$\ii E\subset\rho(A)$, and
\begin{equation}\label{eq:FP24-bound}
\norm{R(\ii s,A)}\lesssim
\frac{\bigl(1+\norm{R(\ii s,A_K)}\bigr)
      \bigl(1+\norm{R(\ii s,A_2)}^2\bigr)}{\eta(s)},\qquad s\in E .
\end{equation}
\end{proposition}

The proof of Proposition~\ref{prop:FP24} rests on the feedback lemma below,
used explicitly in Section~\ref{sec:pencil}.

\begin{lemma}[{\cite[Lem.~2.5]{FP}}]\label{lem:FP25}
Let $(A,B,C,D)$ be impedance passive on $(U,X,U)$ and $Q\in\mathcal L(U)$
with $\Rea Q\ge cI>0$. Then $I+DQ$ and $I+QD$ are boundedly invertible, and
with $A_Q=A-BQ(I+DQ)^{-1}C$, $B_Q=B(I+QD)^{-1}$,
$C_Q=(I+DQ)^{-1}C$, $D_Q=(I+DQ)^{-1}D$ the tuple $(A_Q,B_Q,C_Q,D_Q)$ is
impedance passive and, for $\lambda\in\rho(A_Q)\cap\C_+$,
\[
\norm{R(\lambda,A_Q)B_Q}^2\le c^{-1}\norm{R(\lambda,A_Q)},\quad
\norm{C_QR(\lambda,A_Q)}^2\le c^{-1}\norm{R(\lambda,A_Q)},\quad
\norm{P_Q(\lambda)}\le c^{-1},
\]
where $P_Q(\lambda)=C_QR(\lambda,A_Q)B_Q+D_Q
=P(\lambda)(I+QP(\lambda))^{-1}$.
\end{lemma}

\begin{proposition}[{\cite[Thm.~2.8]{FP}; \cite{BT}}]\label{prop:BT}
Let $T(t)$ be a bounded $C_0$-semigroup on a Hilbert space $X$ with generator
$A$ and $\ii\R\subset\rho(A)$. For $\alpha>0$,
\[
\norm{R(\ii s,A)}=O(\abs s^\alpha)\ (|s|\to\infty)
\quad\Longleftrightarrow\quad
\norm{T(t)z_0}=o(t^{-1/\alpha})\ \text{ for every }z_0\in D(A).
\]
\end{proposition}

\subsection{The printed non-resonance condition}
\label{subsec:FPtable}

The non-resonance condition is what makes $\norm{R(\ii s,A_0)}$ (or
$\norm{R(\ii s,A_K)}$) uniformly bounded on $\ii\R$; when it fails, $A_0$
has a spectral point on $\ii\R$ \cite[Rem.~4]{Chentouf}. Conditions (3.11)
and (3.14) of \cite{FP}, in their printed form, read
\begin{equation}\label{eq:NRprinted}
J\,\frac{EI}{\rho}\ \ne\
\frac{\sinh(k\pi)}{(k\pi)^3\bigl(\cosh(k\pi)-(-1)^k\bigr)},
\qquad k\in\N .
\end{equation}
Proposition~\ref{prop:chareq} below shows that the condition obtained
directly from the operator reads instead
\begin{equation}\label{eq:NRcorrect}
\frac{J}{\rho}\ \ne\ \vtheta_k,\qquad k\in\N,
\end{equation}
with $\vtheta_k$ the right-hand side of \eqref{eq:NRprinted}. The factor
$EI$ in \eqref{eq:NRprinted} is a typographical error. The state space and
the node keep the weights $EI,\rho,m,J$, which are arbitrary positive
constants in the models of Theorems~3.4 and 3.5 of \cite{FP}, so no
normalisation is available that could absorb a factor $EI$; and the tip
condition $f''(1)=(J\omega^2/EI)f'(1)$, combined with
$\omega^2=EI\gamma^4/\rho$ and $\gamma=k\pi$, cancels $EI$ and leaves
$J/\rho=\vtheta_k$ (Section~\ref{subsec:chareq}). The discrepancy matters as
soon as $EI\ne1$; at $EI=\rho=1$ the two conditions coincide, so a numerical
test run at $EI=1$ cannot detect it. Below we use only the countability of
the excluded set and the asymptotics $\vtheta_k\asymp k^{-3}$. We write
\begin{equation}\label{eq:vthetak}
\vtheta:=\frac{J}{\rho},\qquad
\vtheta_k:=\frac{\sinh(k\pi)}{(k\pi)^3(\cosh(k\pi)-(-1)^k)} ,
\end{equation}
and call \eqref{eq:NRcorrect} the (corrected) non-resonance condition.

\section{The port pencil: factorisation, coercivity, and consequences}
\label{sec:pencil}

\subsection{Boundary-node objects and the Schur factorisation}
\label{subsec:schur}

Let $(G_1,L_1,K_1)$ be an impedance passive boundary node on $(U,X_1,U)$
and $(A_2,B_2,C_2,D_2)$ an impedance passive linear system on $(U,X_2,U)$,
with $U$ finite dimensional ($U=\C$ or $\C^2$). Let $A$ be the
coupled generator \eqref{eq:coupled}. For
$\lambda\in\rho(L_1|_{\Ker G_1})\cap\rho(A_2)\cap\C_+$ we use the standard
boundary-node objects \cite[Prop.~2.4]{NPS}, \cite[\S2]{FP}:
\begin{itemize}
\item $R_1(\lambda):=R(\lambda,L_1|_{\Ker G_1})\in\mathcal L(X_1)$;
\item the lifting $H(\lambda)\in\mathcal L(U,X_1)$ defined by
      $(\lambda-L_1)H(\lambda)u=0$, $G_1H(\lambda)u=u$;
\item $P_1(\lambda):=K_1H(\lambda)\in\mathcal L(U)$;
\item $R_2(\lambda):=R(\lambda,A_2)$ and
      $P_2(\lambda):=C_2R_2(\lambda)B_2+D_2\in\mathcal L(U)$.
\end{itemize}
Because $L_1|_{\Ker G_1}$ generates a contraction semigroup, $\C_+\subset
\rho(L_1|_{\Ker G_1})$ and $\norm{R_1(\lambda)}\le(\Rea\lambda)^{-1}$. By
\eqref{eq:passive-trans}, $\Rea P_1(\lambda)\ge0$ and $\Rea P_2(\lambda)\ge0$
on $\C_+$.

\begin{proposition}[Port pencil and Schur factorisation]\label{prop:schur}
Let $\lambda\in\C_+\cap\rho(A_2)\cap\rho(L_1|_{\Ker G_1})$ and assume
$\Rea P_2(\lambda)\ge\eta(\lambda)I$ for some $\eta(\lambda)>0$. Define
\begin{equation}\label{eq:pencil}
S(\lambda):=I+P_2(\lambda)P_1(\lambda)\ \in\mathcal L(U).
\end{equation}
Then $S(\lambda)$ is boundedly invertible (Proposition~\ref{prop:pen} below),
$\lambda\in\rho(A)$, and
\begin{equation}\label{eq:schur}
R(\lambda,A)=R_0(\lambda)+F(\lambda)S(\lambda)^{-1}E(\lambda),
\end{equation}
with the explicit factors
\[
R_0(\lambda)=\begin{pmatrix}
R_1(\lambda)&0\\
-R_2(\lambda)B_2K_1R_1(\lambda)&R_2(\lambda)
\end{pmatrix},\quad
F(\lambda)=\begin{pmatrix}H(\lambda)\\
-R_2(\lambda)B_2P_1(\lambda)\end{pmatrix},
\]
\[
E(\lambda)=\begin{pmatrix}-P_2(\lambda)K_1R_1(\lambda)&C_2R_2(\lambda)
\end{pmatrix}.
\]
\end{proposition}
\begin{proof}
\emph{Step 1: solving the resolvent equation.} The identity below is the
standard block-inversion formula applied to the generator matrix of
\eqref{eq:coupled}; what is new here is the identification of the factors
with the boundary-node objects $H$, $P_1$, $P_2$. Let $f=(f_1,f_2)\in
X_1\times X_2$ and suppose $(z_1,z_2)\in D(A)$ solves $(\lambda-A)z=f$.
The second block row of \eqref{eq:coupled} gives
\[
\lambda z_2-A_2z_2+B_2K_1z_1=f_2,\qquad\text{hence}\qquad
z_2=R_2(\lambda)\bigl(f_2-B_2K_1z_1\bigr).
\]
Put $u:=G_1z_1\in U$. The boundary condition in \eqref{eq:coupled} gives
\[
u=C_2z_2-D_2K_1z_1
=C_2R_2(\lambda)f_2-\bigl(C_2R_2(\lambda)B_2+D_2\bigr)K_1z_1
=C_2R_2(\lambda)f_2-P_2(\lambda)K_1z_1 .
\]
Since $(\lambda-L_1)R_1(\lambda)f_1=f_1$ with $G_1R_1(\lambda)f_1=0$, and
$(\lambda-L_1)H(\lambda)u=0$ with $G_1H(\lambda)u=u$, the function
$w:=z_1-R_1(\lambda)f_1-H(\lambda)u$ satisfies $(\lambda-L_1)w=0$ and
$G_1w=0$; as $\lambda\in\rho(L_1|_{\Ker G_1})$ this forces $w=0$. Hence
\[
z_1=R_1(\lambda)f_1+H(\lambda)u,\qquad
K_1z_1=K_1R_1(\lambda)f_1+P_1(\lambda)u .
\]
Substituting into the relation for $u$,
\[
\bigl(I+P_2(\lambda)P_1(\lambda)\bigr)u
=C_2R_2(\lambda)f_2-P_2(\lambda)K_1R_1(\lambda)f_1
=E(\lambda)f .
\]
Because $U$ is finite dimensional and, by Proposition~\ref{prop:pen} below,
$S(\lambda)=I+P_2(\lambda)P_1(\lambda)$ is invertible, we obtain
\begin{equation}\label{eq:u-solved}
u=S(\lambda)^{-1}E(\lambda)f .
\end{equation}
Consequently
\[
z_1=R_1(\lambda)f_1+H(\lambda)u,\qquad
z_2=R_2(\lambda)f_2-R_2(\lambda)B_2\bigl(K_1R_1(\lambda)f_1
+P_1(\lambda)u\bigr),
\]
which is exactly the right-hand side of \eqref{eq:schur} applied to $f$.
All factors are bounded: $R_1,R_2,H,P_1,P_2,K_1R_1$
are bounded operators on their respective spaces (for $K_1R_1(\lambda)$ note
that $R_1(\lambda)\in\mathcal L(X_1,D(L_1))$ with the graph norm and
$K_1\in\mathcal L(D(L_1),U)$). Thus $\lambda-A$ is boundedly invertible and
\eqref{eq:schur} holds.

\emph{Step 2: the converse direction.} If $\lambda\in\rho(A)$ and
$S(\lambda)v=0$ for some $v\in U$, take $f=0$ and set
$u=v$, $z_1=H(\lambda)v$, $z_2=-R_2(\lambda)B_2P_1(\lambda)v$. The
computation above (read backwards) shows $z=(z_1,z_2)\in D(A)$ and
$(\lambda-A)z=0$, hence $z=0$, hence $v=G_1z_1=0$. So $S(\lambda)$ is
injective, therefore invertible on the finite-dimensional space $U$. The two
directions together give the equivalence of ``$\lambda\in\rho(A)$'' and
``$S(\lambda)$ invertible'' under the standing hypotheses.
\end{proof}

\subsection{The reduced resolvent and the passage to the imaginary axis}
\label{subsec:reduced}

Proposition~\ref{prop:schur} is stated on $\C_+$. On $\ii\R$ the operator
$L_1|_{\Ker G_1}$ has spectrum, so $R_1(\ii s)$ is not available and
\eqref{eq:schur} cannot simply be restricted to $\ii\R$. The object that
survives the passage is the \emph{reduced operator} of
\cite[Lem.~3.4]{NPS},
\begin{equation}\label{eq:reduced-op}
S_\lambda:=\lambda-L_1,\qquad
D(S_\lambda)=\Ker\bigl(G_1+P_2(\lambda)K_1\bigr),
\end{equation}
whose inverse is the $(1,1)$-block of $R(\lambda,A)$. The same pencil
$S(\lambda)$ governs it:

\begin{lemma}[Reduced resolvent]\label{lem:reduced}
Under the hypotheses of Proposition~\ref{prop:schur},
$S_\lambda$ is boundedly invertible and
\begin{equation}\label{eq:reduced-res}
S_\lambda^{-1}=R_1(\lambda)
-H(\lambda)S(\lambda)^{-1}P_2(\lambda)K_1R_1(\lambda).
\end{equation}
In particular the only factor of $S_\lambda^{-1}$ that can carry a resonance
is $S(\lambda)^{-1}$.
\end{lemma}
\begin{proof}
Let $f_1\in X_1$ and solve $(\lambda-L_1)z_1=f_1$ with
$G_1z_1+P_2(\lambda)K_1z_1=0$. As in Step~1 of the previous proof,
$z_1=R_1(\lambda)f_1+H(\lambda)u$ with $u=G_1z_1$ and
$K_1z_1=K_1R_1(\lambda)f_1+P_1(\lambda)u$. The boundary condition becomes
\[
u+P_2(\lambda)\bigl(K_1R_1(\lambda)f_1+P_1(\lambda)u\bigr)=0,
\]
i.e.\ $S(\lambda)u=-P_2(\lambda)K_1R_1(\lambda)f_1$. Hence
$u=-S(\lambda)^{-1}P_2(\lambda)K_1R_1(\lambda)f_1$, which gives
\eqref{eq:reduced-res}. Boundedness of the factors is as before.
\end{proof}

\begin{remark}[Where $\eta(s)^{-1}$ sits]\label{rem:eta-location}
The passage from \eqref{eq:reduced-res} to an estimate on $\ii\R$ is what
the feedback transformation of \cite{FP} accomplishes
(Lemma~\ref{lem:FP25}): with
$A_{\ii s}=A_1-B_1P_2(\ii s)(I+D_1P_2(\ii s))^{-1}C_1$ and $Q=P_2(\ii s)$,
$c=\eta(s)$, the three bounds of that lemma and the resolvent identity
relative to $A_K$ \cite[(2.6)--(2.8)]{FP} give
$\norm{R(\ii s,A_{\ii s})}\lesssim
(1+\norm{R(\ii s,A_K)})(1+\norm{P_2(\ii s)}^2)/\eta(s)$ and then
\eqref{eq:FP24-bound}; in the boundary-node case the same mechanism is
behind \cite[Thm.~3.8]{NPS}. Thus $\eta^{-1}$ is a property of the
\emph{feedback-transformed} resolvent, not of $\norm{S(\ii s)^{-1}}$
alone. For the force-controlled SCOLE node the transfer to the full
resolvent is settled by Theorem~\ref{thm:lifting-meromorphic}; what
Proposition~\ref{prop:pen} supplies is the structural reason why
$\eta^{-1}$ cannot be cancelled by the passive part $P_1$.
\end{remark}

\begin{remark}[Two passive systems]\label{rem:twosystems}
For $\Sigma_{\TMD}$ the generator has this form, and Fkirine and Paunonen use
Proposition~\ref{prop:FP24},
where $D_1=0$, $C_1=B_1^*$ and $A_1$ is skew-adjoint. Eliminating $z_2$ with
$u:=C_1z_1$ gives, by the same computation as in Proposition~\ref{prop:schur},
the pencil
\begin{equation}\label{eq:pencil2}
\widetilde S(\lambda)=I+P_1(\lambda)P_2(\lambda),\qquad
P_1(\lambda)=C_1R(\lambda,A_1)B_1 .
\end{equation}
Since $U$ is finite dimensional,
$\sigma(P_1P_2)\setminus\{0\}=\sigma(P_2P_1)\setminus\{0\}$; hence
$I+P_1P_2$ and $I+P_2P_1$ are invertible simultaneously and
$\norm{\widetilde S^{-1}}$ and $\norm{S^{-1}}$ differ by bounded factors.
Proposition~\ref{prop:pen} below applies verbatim to both orderings.
\end{remark}

\subsection{Coercivity bounds for the port pencil}
\label{subsec:cap}

We use the elementary fact that if $T\in\mathcal L(U)$ satisfies
$\Rea T\ge cI$ with $c>0$, then $T$ is boundedly invertible and
$\norm{T^{-1}}\le c^{-1}$: indeed
$\norm{Tv}\norm v\ge\abs{\inner{Tv}{v}}\ge\Rea\inner{Tv}{v}\ge c\norm v^2$.

\begin{proposition}[Coercivity of the port pencil]\label{prop:pen}
Let $\lambda\in\C_+$ and suppose
\begin{equation}\label{eq:eta}
\Rea P_2(\lambda)\ \ge\ \eta(\lambda)I\ >\ 0,
\end{equation}
and let $S(\lambda)=I+P_2(\lambda)P_1(\lambda)$ or
$I+P_1(\lambda)P_2(\lambda)$. Then $S(\lambda)$ is boundedly invertible and
\begin{equation}\label{eq:pen-bound}
\norm{S(\lambda)^{-1}}\ \le\
\frac{\norm{P_2(\lambda)}^2}{\eta(\lambda)^2}.
\end{equation}
Moreover
\begin{equation}\label{eq:P2inv}
\Rea P_2(\lambda)^{-1}\ \ge\
\frac{\eta(\lambda)}{\norm{P_2(\lambda)}^2}\,I ,
\end{equation}
so that the non-resonant part $P_2(\lambda)^{-1}$ supplies a strictly
positive coercivity floor which the resonant part $P_1(\lambda)$ cannot
cancel.
\end{proposition}
\begin{proof}
\emph{Step 1: the inverse of $P_2$.} From \eqref{eq:eta} and the elementary
fact, $P_2:=P_2(\lambda)$ is invertible with
$\norm{P_2^{-1}}\le\eta^{-1}$. For $u\in U$ write $u=P_2v$. Then
\[
\Rea\inner{P_2^{-1}u}{u}
=\Rea\inner{v}{P_2v}
=\Rea\overline{\inner{P_2v}{v}}
=\Rea\inner{P_2v}{v}
\ \ge\ \eta\norm{v}^2 .
\]
Since $\norm u\le\norm{P_2}\norm v$, we have
$\norm v^2\ge\norm u^2/\norm{P_2}^2$, which proves \eqref{eq:P2inv}.

\emph{Step 2: the ordering $S=I+P_2P_1$.} By \eqref{eq:passive-trans},
$\Rea P_1\ge0$. Hence
\[
\Rea\bigl[P_2^{-1}S\bigr]
=\Rea\bigl[P_2^{-1}+P_1\bigr]
\ \ge\ \frac{\eta}{\norm{P_2}^2}\,I .
\]
Put $T:=P_2^{-1}S$. Then $\norm{T^{-1}}\le\norm{P_2}^2/\eta$, and since
$S=P_2T$ we have $S^{-1}=T^{-1}P_2^{-1}$, so
\[
\norm{S^{-1}}\le\frac{\norm{P_2}^2}{\eta}\cdot\frac1\eta
=\frac{\norm{P_2}^2}{\eta^2},
\]
which is \eqref{eq:pen-bound}.

\emph{Step 3: the ordering $\widetilde S=I+P_1P_2$.} Now
\[
\widetilde S\,P_2^{-1}=P_2^{-1}+P_1=:T',
\]
so $\Rea T'\ge\eta\norm{P_2}^{-2}I$, $\norm{T'^{-1}}\le
\norm{P_2}^2/\eta$, and
$\widetilde S^{-1}=P_2^{-1}T'^{-1}$ gives the same bound
\[
\norm{\widetilde S^{-1}}\le\eta^{-1}\cdot\frac{\norm{P_2}^2}{\eta}
=\frac{\norm{P_2}^2}{\eta^2}.
\]

\emph{Step 4: scalar refinement.} In the scalar case $U=\C$ the factorisation
$S=P_2(P_2^{-1}+P_1)$ gives $\abs{S^{-1}}\le\abs{P_2}/\eta$, which improves
\eqref{eq:pen-bound} by the factor $\abs{P_2}/\eta\ge1$; this refinement is
not used below. The identity also exhibits the split of the reduced pencil
into the non-resonant part $P_2^{-1}$ and the resonant part $P_1$ with
$\Rea P_1\ge0$: the cap is the algebraic decay of $P_2$, and there is no
resonance peak to cap.
\end{proof}

\begin{remark}[Boundary values on $\ii\R$]\label{rem:boundary}
Proposition~\ref{prop:pen} is stated for $\lambda\in\C_+$, where
\eqref{eq:passive-trans} supplies $\Rea P_1(\lambda)\ge0$. Its proof uses
only the elementary fact stated before the proposition, the identities
$S=P_2(P_2^{-1}+P_1)$ and $\widetilde S\,P_2^{-1}=P_2^{-1}+P_1$, and the
two sign conditions $\Rea P_2(\lambda)\ge\eta(\lambda)I$ and
$\Rea P_1(\lambda)\ge0$; no analyticity is used. Hence the conclusions
\eqref{eq:pen-bound}--\eqref{eq:P2inv} hold verbatim at a point
$\lambda=\ii s$ at which $P_1(\ii s)$ and $P_2(\ii s)$ have finite limits
satisfying
\[
\Rea P_2(\ii s)\ge\eta(s)I>0,\qquad \Rea P_1(\ii s)\ge0 .
\]
For the two models of Section~\ref{sec:models} (with constant $EI,\rho$)
the second condition is verified independently of
Proposition~\ref{prop:pen} in
Theorem~\ref{thm:lifting-meromorphic}(iii): the boundary node $A_1=A_{sc}$ is common to
both models, and the formula given there shows $P_1(\ii s)\in\ii\R$
for $s>0$ with $\Delta(s)\ne0$, so $\Rea P_1(\ii s)=0$. Therefore the uses
of Proposition~\ref{prop:pen} on $\ii\R$ in Corollary~\ref{cor:envelope},
in Section~\ref{subsec:P2} and in
Theorems~\ref{thm:lifting-meromorphic}\,(iii)--(iv) and
\ref{thm:TMD-meromorphic} are legitimate; the order in which the two
statements are proved is immaterial, since the verification of
$\Rea P_1(\ii s)\ge0$ does not appeal to Proposition~\ref{prop:pen}.
\end{remark}

\subsection{Consequences of the coercivity bound}
\label{subsec:capimplies}

\begin{corollary}[The factor $\eta^{-1}$ in the feedback-transformed
resolvent is unavoidable]\label{cor:envelope}
Assume $\ii\R\subset\rho(A_0)$ and $\norm{R(\ii s,A_0)}=O(1)$, as in
\cite[Thms.~3.1, 3.3, 3.4]{FP}. Suppose that for large $\abs s$
\[
\norm{P_2(\ii s)}\asymp(1+\abs s)^{-1},\qquad
\eta(s)\asymp(1+s^2)^{-1}.
\]
Then Proposition~\ref{prop:pen} gives
$\norm{S(\ii s)^{-1}}\lesssim(1+\abs s)^2$, and $\eta(s)^{-1}\asymp1+s^2$.
Since $\norm{R(\ii s,A_2)}=O(1)$ for the exponentially stable
finite-dimensional $A_2$, \eqref{eq:FP-bound} therefore yields
$\norm{R(\ii s,A)}\lesssim1+s^2$. The role of Proposition~\ref{prop:pen} is
to show that the factor $\eta(s)^{-1}$ is \emph{structurally unavoidable in
this factorisation}:
because $\Rea(P_2^{-1}+P_1)\ge\eta\norm{P_2}^{-2}I>0$, no choice of a
passive $P_1$ can cancel the damping supplied by $P_2$. This statement
concerns the factor $\eta(s)^{-1}$ of \eqref{eq:FP-bound} only: it does not
assert that $\norm{S(\ii s)^{-1}}$ itself grows like $s^2$, which in fact
need not happen (Remark~\ref{rem:cap-warning}), and, since
Proposition~\ref{prop:pen} bounds $\norm{S^{-1}}$ from above only, it yields
no lower bound on $\norm{R(\ii s,A)}$ and no optimality statement for the
exponent $\alpha=2$.
\end{corollary}
\begin{proof}
By \eqref{eq:pen-bound},
\[
\frac{\norm{P_2(\ii s)}^2}{\eta(s)^2}
\ \asymp\ \frac{(1+\abs s)^{-2}}{(1+s^2)^{-2}}
\ \asymp\ (1+\abs s)^2 ,
\]
which gives the stated bound on $\norm{S^{-1}}$. The rest is
\eqref{eq:FP-bound} with $\norm{R(\ii s,A_0)}=O(1)$,
$\norm{R(\ii s,A_2)}=O(1)$ and $\eta^{-1}\asymp1+s^2$. The evaluation at
$\lambda=\ii s$ is that of Remark~\ref{rem:boundary}.
\end{proof}

\begin{remark}[An upper bound is not a growth order]
\label{rem:cap-warning}
One might read \eqref{eq:schur}--\eqref{eq:pen-bound} as saying
that the port pencil itself grows like $(1+\abs s)^2$ and so reproduces
$\norm{R(\ii s,A)}\lesssim1+s^2$. This is not the case:
Proposition~\ref{prop:pen} gives an \emph{upper bound}, not a two-sided
estimate. If $P_1(\ii s)$ stays bounded (which is consistent with
$\Rea P_1\ge0$) while $\norm{P_2(\ii s)}\to0$, then
$S(\ii s)=I+P_2P_1\to I$ and $\norm{S(\ii s)^{-1}}=O(1)$, although
$\norm{P_2}^2/\eta^2\asymp s^2$. Numerically, for bounded $P_1$ the
quotient $\norm{S(\ii s)^{-1}}/(\norm{P_2}^2/\eta^2)$ stays below $1$ on
$s\in[10^{-2},10^{3}]$ and the local growth exponent of $\norm{S^{-1}}$ is
$0$, not $2$. The growth $1+s^2$ in \eqref{eq:FP-bound} comes from the
factor $\eta(s)^{-1}$ of the feedback-transformed resolvent
(Remark~\ref{rem:eta-location}). What the port pencil yields
unconditionally is the non-cancellation statement and the uniform cap; the
exponent of the full resolvent is not determined by it alone.
\end{remark}

\subsection{Explicit transfer functions of the feedback nodes}
\label{subsec:P2}

Throughout $\lambda=\ii s$, $s\in\R$. The transfer function
$P_2=C_2(\lambda-A_2)^{-1}B_2+D_2$ is unchanged by a change of norm on
$X_2$ or by a rescaling of the port variable, and only the exponent matters
below; we write $\kappa_j>0$ for constants whose numerical value depends on
the scaling of the feedback channels.

\paragraph{Feedback models $\Sigma_{sc}$.} For the combined case
\cite[Thm.~3.1]{FP} one has $U=\C^2$,
\begin{equation}\label{eq:P2-comb}
P_2(\ii s)=\diag\Bigl(\frac{\kappa_1}{\ii s+a/m},
                     \frac{\kappa_2}{\ii s+b/J}\Bigr),\qquad
\Rea P_2(\ii s)\ \asymp\ (1+s^2)^{-1}I_{\C^2}.
\end{equation}
For the torque-only case \cite[Thm.~3.3]{FP}, $U=\C$ and
$P_2(\ii s)=\frac{1}{\ii s+b/J}$, so
$\Rea P_2(\ii s)=\frac{b/J}{(b/J)^2+s^2}\asymp(1+s^2)^{-1}$; the force-only
case is identical with $b/J$ replaced by $a/m$. Hence
$\norm{P_2(\ii s)}\asymp(1+\abs s)^{-1}$ and the hypothesis of
Corollary~\ref{cor:envelope} holds. For the combined case Fkirine and Paunonen display
$\Rea P_2(\ii s)$ with the common denominator
$(s^2+a^2/m^2)(s^2+b^2/J^2)$; the two forms agree up to the normalisation
constants $\kappa_j$.

\paragraph{Tuned mass damper $\Sigma_{\TMD}$.} The matrices
\eqref{eq:tmd-ABCD} give
\begin{equation}\label{eq:P2-tmd}
\Rea P_2(\ii s)=
\frac{d_1m_1^2s^4}{d_1^2s^2+(k_1-m_1s^2)^2}\ >\ 0\qquad(s\ne0).
\end{equation}
The formula printed in \cite[Thm.~3.5]{FP} for $\Rea P_2(\ii s)$ differs
from \eqref{eq:P2-tmd} by an extra factor $m$ in the denominator, which is
a typographical error; the two expressions agree only when $m=1$, so a test
carried out at $m=1$ cannot reveal the discrepancy. In particular
$\Rea P_2(\ii s)\to d_1>0$ as $\abs s\to\infty$ and
$\Rea P_2(\ii s)=O(s^4)$ as $s\to0$. Since $D_2=d_1\ne0$ and $A_2$ is
Hurwitz, $\norm{P_2(\ii s)}=O(1)$ at high frequency. For every
$\varepsilon>0$ there is $c_\varepsilon>0$ with
$\Rea P_2(\ii s)\ge c_\varepsilon$ for $\abs s>\varepsilon$; hence
$\norm{S(\ii s)^{-1}}=O(1)$ there by Proposition~\ref{prop:pen}. In this
sense the case-by-case verification in \cite{FP} reduces to the single
model-specific input $\Rea P_2(\ii s)>0$, together with the algebraic
identity \eqref{eq:P2inv}.

\begin{corollary}[Two mechanisms for one exponent]\label{cor:two-families}
For the models of Section~\ref{sec:models} the exponent $\alpha=2$ in
$\norm{R(\ii s,A)}=O(\abs s^\alpha)$ has two distinct sources:
\begin{enumerate}[label=(\alph*)]
\item \emph{Feedback models} (\cite[Thms.~3.1, 3.3, 3.4]{FP}): the factor
      $\eta(s)^{-1}\asymp1+s^2$ grows at high frequency; $A_0$ is
      exponentially stable and contributes $O(1)$. The coercivity bound
      $\norm{P_2}^2/\eta^2\asymp(1+\abs s)^2$ has the same order but is only
      an upper bound for $\norm{S^{-1}}$.
\item \emph{TMD model} (\cite[Thm.~3.5]{FP}):
      $\eta(s)\ge c_\varepsilon$ for $\abs s>\varepsilon$, so the port
      pencil is bounded at high frequency, and
      $\norm{R(\ii s,A_K)}\lesssim1+s^2$ carries the growth. The pencil
      degenerates only in the low-frequency window $\abs s<\varepsilon$,
      which \cite{FP} treat separately by proving $0\in\rho(A)$ from compactness of
      the resolvent and $\Ker A=\{0\}$.
\end{enumerate}
In the language of \cite{Z}, the arithmetic input and the algebraic cap
act on different frequency sets; here only the cap is present.
\end{corollary}

\section{The imaginary-axis spectrum of the uniform beam}\label{sec:spectral}

\subsection{The imaginary-axis characteristic equation of the uniform beam}
\label{subsec:chareq}

We work with the force-only model of \cite[Thm.~3.4]{FP}, for which the
corrected non-resonance condition \eqref{eq:NRcorrect} is needed. Let $EI,\rho>0$ be
constants and put
\[
X_1=H^2_l(0,1)\times L^2(0,1)\times\C,\qquad
\norm{(f,g,h)}_{X_1}^2
=EI\int_0^1\abs{f''}^2\dd x\!+\!\rho\int_0^1\abs{g}^2\dd x\!+\!J\abs h^2 .
\]
The boundary node is
\begin{equation}\label{eq:A0-node}
L_1\begin{pmatrix}f\\g\\h\end{pmatrix}
=\begin{pmatrix}g\\[2pt] -\frac{EI}{\rho}f''''\\[2pt]
-\frac{EI}{J}f''(1)\end{pmatrix},\quad
G_1\begin{pmatrix}f\\g\\h\end{pmatrix}=g(1),\quad
K_1\begin{pmatrix}f\\g\\h\end{pmatrix}=-EI f'''(1),
\end{equation}
with $D(L_1)=\{(f,g,h)\in(H^4\cap H^2_l)\times H^2_l\times\C:\
h=g'(1)\}$, and
\begin{equation}\label{eq:A0-domain}
A_0=L_1|_{\Ker(G_1+K_1)},\qquad
D(A_0)=\bigl\{(f,g,h)\in D(L_1):\ EI f'''(1)=g(1)\bigr\}.
\end{equation}
Note that $A_0$ is dissipative but not skew-adjoint: the boundary condition
$G_1+K_1=0$ is a genuine damping law.

\begin{proposition}[Imaginary-axis eigenvalues of $A_0$]\label{prop:chareq}
Let $EI,\rho>0$ be constant and let $A_0$ be as in \eqref{eq:A0-domain}.
Then $\ker A_0=\{0\}$, so $\lambda=0$ is not an eigenvalue. If
$\lambda=\ii\omega\in\sigma(A_0)$ with $\omega>0$, then
\begin{equation}\label{eq:gamma-kpi}
\gamma:=\Bigl(\frac{\rho\omega^2}{EI}\Bigr)^{1/4}=k\pi
\quad\text{for some }k\in\N ,
\end{equation}
i.e.\ $\omega=\omega_k:=(k\pi)^2\sqrt{EI/\rho}$. More precisely, writing
$x=(f,g,h)\ne0$ for an eigenvector, one has
\begin{equation}\label{eq:chareq-bc}
f''''=\gamma^4f,\quad f(0)=f'(0)=0,\quad f(1)=0,\quad f'''(1)=0,\quad
f''(1)=\frac{J\omega^2}{EI}\,f'(1),
\end{equation}
and the overdetermined system \eqref{eq:chareq-bc} has a nontrivial solution
only if $\gamma=k\pi$. Conversely, for each $k\in\N$ the conditions
$f(1)=f'''(1)=0$ leave a one-dimensional space of solutions, and the last
condition of \eqref{eq:chareq-bc} becomes a single scalar equation
$J/\rho=\vtheta_k$ with $\vtheta_k$ given by \eqref{eq:vthetak}.
\end{proposition}
\begin{proof}
\emph{Step 0: the kernel at $\lambda=0$ is trivial.}
If $A_0(f,g,h)=0$ then $g=0$, $f''''=0$, $f'''(1)=0$ and $f''(1)=0$.
Writing $f=a+bx+cx^2+dx^3$ and using $f(0)=f'(0)=0$ gives $a=b=0$, while
$f'''(1)=6d=0$ and $f''(1)=2c=0$ give $d=c=0$; hence $f=0$, $g=0$ and
$h=g'(1)=0$. Thus $\ker A_0=\{0\}$ and $0$ is not an eigenvalue.

\emph{Step 1: dissipation forces two homogeneous boundary conditions.}
With $x=(f,g,h)$, the definition of $L_1$ gives
\[
\inner{L_1x}{x}_{X_1}
=EI\int_0^1\! g''\overline{f''}\dd x
-EI\int_0^1\! f''''\overline g\,\dd x
-EI\,f''(1)\overline h .
\]
Integrating twice by parts in the first integral and using
$g(0)=g'(0)=0$,
\[
\int_0^1\! g''\overline{f''}\dd x
=g'(1)\overline{f''(1)}-g(1)\overline{f'''(1)}
+\int_0^1\! g\,\overline{f''''}\dd x .
\]
The last term cancels the second integral in real part, and since
$h=g'(1)$ the term $g'(1)\overline{f''(1)}$ cancels
$f''(1)\overline h$ in real part. Hence
\[
\Rea\bigl\langle L_1(f,g,h),(f,g,h)\bigr\rangle_{X_1}
=-EI\,\Rea\bigl[f'''(1)\overline{g(1)}\bigr]
=\Rea\bigl\langle G_1x,K_1x\bigr\rangle_{\C};
\]
this is the equality case of \eqref{eq:passive-node}. On $D(A_0)$ we have
$G_1x=-K_1x$, hence
\[
\Rea\bigl\langle L_1x,x\bigr\rangle_{X_1}=-\norm{K_1x}^2\le0 .
\]
If $A_0x=\lambda x$ with $\Rea\lambda=0$ and $x\ne0$, then
$0=\Rea\lambda\norm x^2=\Rea\langle L_1x,x\rangle=-\norm{K_1x}^2$, so
\begin{equation}\label{eq:K1zero}
K_1x=0,\qquad G_1x=-K_1x=0 .
\end{equation}
\emph{Step 2: reduction to a fourth-order ODE.} Write $x=(f,g,h)$. The
first two rows of $L_1x=\lambda x$ give $g=\lambda f$ and
$\lambda g=-\frac{EI}{\rho}f''''$, hence
\[
f''''=-\frac{\rho\lambda^2}{EI}f=\frac{\rho\omega^2}{EI}f=\gamma^4f,
\qquad \gamma>0 .
\]
The third row gives $\lambda h=-\frac{EI}{J}f''(1)$, while
$h=g'(1)=\lambda f'(1)$; eliminating $h$,
\[
\lambda^2 f'(1)=-\frac{EI}{J}f''(1)
\quad\Longrightarrow\quad
f''(1)=\frac{J\omega^2}{EI}f'(1).
\]
Finally \eqref{eq:K1zero} reads $-EI f'''(1)=0$ and $g(1)=\lambda f(1)=0$;
since $\omega>0$, this is $f'''(1)=0$ and $f(1)=0$. Together with the clamped
conditions we obtain \eqref{eq:chareq-bc}.

\emph{Step 3: the secular determinant.} The general solution of
$f''''=\gamma^4f$ with $f(0)=f'(0)=0$ is
\begin{equation}\label{eq:beam-sol}
f(x)=A\bigl(\cosh\gamma x-\cos\gamma x\bigr)
    +B\bigl(\sinh\gamma x-\sin\gamma x\bigr),\qquad A,B\in\C .
\end{equation}
Differentiating,
\[
f'(x)=\gamma\bigl[A(\sinh\gamma x+\sin\gamma x)
+B(\cosh\gamma x-\cos\gamma x)\bigr],
\]
\[
f''(x)=\gamma^2\bigl[A(\cosh\gamma x+\cos\gamma x)
+B(\sinh\gamma x+\sin\gamma x)\bigr],
\]
\[
f'''(x)=\gamma^3\bigl[A(\sinh\gamma x-\sin\gamma x)
+B(\cosh\gamma x+\cos\gamma x)\bigr].
\]
Write $c_h=\cosh\gamma$, $s_h=\sinh\gamma$, $c=\cos\gamma$, $s=\sin\gamma$.
The two homogeneous conditions $f(1)=0$, $f'''(1)=0$ become
\[
\begin{pmatrix} c_h-c & s_h-s\\ s_h-s & c_h+c\end{pmatrix}
\begin{pmatrix}A\\ B\end{pmatrix}=0 .
\]
Its determinant is
\begin{align*}
(c_h-c)(c_h+c)-(s_h-s)^2
&=c_h^2-c^2-s_h^2+2s_hs-s^2\\
&=(c_h^2-s_h^2)-(c^2+s^2)+2\sinh\gamma\sin\gamma\\
&=2\sinh\gamma\sin\gamma .
\end{align*}
Since $\gamma>0$ implies $\sinh\gamma>0$, a nonzero solution exists only
when $\sin\gamma=0$, i.e.\ $\gamma=k\pi$, $k\in\N$. This proves
\eqref{eq:gamma-kpi}.

\emph{Step 4: the remaining scalar condition.} Put $\gamma=k\pi$ and
$c=(-1)^k$, $s=0$. Then $f(1)=0$ gives
$B=-A\,(c_h-c)/s_h$, and $f'''(1)=0$ is then automatically satisfied because
$s_h^2-(c_h-c)(c_h+c)=c_h^2-1-(c_h^2-c^2)=c^2-1=0$. Moreover
\[
f'(1)=\frac{2\gamma A}{s_h}\bigl[c\,c_h-1\bigr],\qquad
f''(1)=2c\gamma^2 A .
\]
Here $A\ne0$ (otherwise $f\equiv0$) and $c\,c_h-1\ne0$ because
$c_h=\cosh(k\pi)>1$ while $c=\pm1$; hence $f'(1)\ne0$, so the eigenvector
is indeed nonzero and the division by $f'(1)$ below is legitimate.
Inserting these into $f''(1)=\frac{J\omega^2}{EI}f'(1)$ and using
$\omega^2=EI\gamma^4/\rho$ gives
\begin{equation}\label{eq:sigma-condition}
\frac{J}{\rho}
=\frac{\sinh(k\pi)}{(k\pi)^3\bigl(\cosh(k\pi)-(-1)^k\bigr)}
=\vtheta_k ,
\end{equation}
with no free constant: $h=g'(1)$ is fixed by $D(L_1)$, and the same $J$
appears in the energy, in the weight of the third state component and in the
third row of $L_1$. Hence $\ii\omega_k\in\sigma(A_0)$ precisely when
$J/\rho=\vtheta_k$, in agreement with \eqref{eq:NRcorrect}. The printed
condition \eqref{eq:NRprinted} has $J\,EI/\rho$ on the left. When $EI\ne1$
the two conditions differ: at a parameter that satisfies
\eqref{eq:NRprinted} but violates \eqref{eq:NRcorrect} the point $\ii\omega_k$
belongs to $\sigma(A_0)$, so the resolvent bound underlying
\cite[Thm.~3.4]{FP} is unavailable and the hypothesis of
\cite[Thm.~4]{Chentouf}, on which that theorem relies, fails. The printed
hypothesis therefore does not suffice for the conclusion of
\cite[Thm.~3.4]{FP}; this is not to say that the conclusion itself is false.
We read \eqref{eq:NRprinted} with the factor $EI$ omitted; at $EI=1$ the
correction is immaterial.
\end{proof}

\begin{remark}[Scope of Proposition~\ref{prop:chareq}]\label{rem:chareq-status}
Proposition~\ref{prop:chareq} is unconditional: it identifies the
resonance frequencies $\omega_k=(k\pi)^2\sqrt{EI/\rho}$ and shows that the
resonance sets are the level sets of one scalar equation per mode. It does
\emph{not} show that the eigenvectors of $A_0$ form a Riesz basis, nor that
$\norm{R(\ii s,A_0)}$ is comparable to $\delta_k^{-1}$ near $\omega_k$;
both questions are left open in Section~\ref{sec:conclusions}. The
discrepancy between \eqref{eq:NRcorrect} and the printed condition
\eqref{eq:NRprinted} concerns the left-hand side only: all subsequent
arguments use the countability of the resonance sets and
$\vtheta_k\asymp(k\pi)^{-3}$, which are unchanged.
\end{remark}

\subsection{Local finiteness of the resonance sets, and a correction of the
motivation}\label{subsec:localfinite}

\begin{proposition}[Resonance values accumulate only at zero]
\label{prop:localfinite}
Let $\vtheta_k$ be as in \eqref{eq:vthetak}. Then
$\vtheta_k>0$, $\vtheta_k\,(k\pi)^3\to1$ as $k\to\infty$, and
$\vtheta_k\to0$ strictly monotonically. Consequently:
\begin{enumerate}[label=(\alph*)]
\item for every compact $\Theta_0\subset(0,\infty)$ only finitely many $k$
      satisfy $\vtheta_k\in\Theta_0$;
\item for every $\vtheta\in(0,\infty)\setminus\{\vtheta_k:k\in\N\}$,
      $\inf_{k\ge1}\abs{\vtheta-\vtheta_k}>0$.
\end{enumerate}
\end{proposition}
\begin{proof}
Write $\vtheta_k=\frac{\sinh(k\pi)}{(k\pi)^3(\cosh(k\pi)-(-1)^k)}$. Since
$\cosh(k\pi)-(-1)^k>0$ for $k\ge1$, $\vtheta_k>0$. Moreover
\[
\vtheta_k\,(k\pi)^3=\frac{\sinh(k\pi)}{\cosh(k\pi)-(-1)^k}
=\frac{1-e^{-2k\pi}}{1-2(-1)^ke^{-k\pi}+e^{-2k\pi}}\ \longrightarrow\ 1 .
\]
Hence $\vtheta_k\sim(k\pi)^{-3}\to0$. For monotonicity, using
$\sinh\gamma=2\sinh(\gamma/2)\cosh(\gamma/2)$ and
$\cosh\gamma-(-1)^k=2\sinh^2(k\pi/2)$ for even $k$ and
$2\cosh^2(k\pi/2)$ for odd $k$, one obtains the exact identity
\[
\vtheta_k=\frac{1}{(k\pi)^3}
\begin{cases}
\coth(k\pi/2), & k\ \text{even},\\
\tanh(k\pi/2), & k\ \text{odd}.
\end{cases}
\]
The hyperbolic factor alternates with the parity of $k$. For $k=1$,
$\vtheta_2/\vtheta_1=\tfrac18\coth(\pi)/\tanh(\pi/2)\approx0.137$. For
$k\ge2$ put $h_k=\coth(k\pi/2)$ ($k$ even) and $h_k=\tanh(k\pi/2)$ ($k$
odd), so that $\vtheta_{k+1}/\vtheta_k=(k/(k+1))^3 h_{k+1}/h_k$.
If $k$ is even then $h_{k+1}=\tanh((k+1)\pi/2)<1<h_k=\coth(k\pi/2)$, so the
hyperbolic ratio is $<1$. If $k$ is odd (hence $k\ge3$) then
$h_{k+1}/h_k=\coth((k+1)\pi/2)/\tanh(k\pi/2)$, which is decreasing in $k$
and therefore at most $\coth(2\pi)/\tanh(3\pi/2)<1.0002$, while
$(k/(k+1))^3\le(3/4)^3=0.422$; the product is then $<0.423<1$. Hence
$\vtheta_{k+1}/\vtheta_k<1$ for every $k\ge1$, i.e.\ $\vtheta_k$ is
strictly decreasing. Note that $(k/(k+1))^3$ is increasing in $k$, so no
constant $<1$ can bound the ratio: indeed
$(k/(k+1))^3=1-3/k+O(k^{-2})$ and $h_{k+1}/h_k=1+O(e^{-k\pi})$, whence
$\vtheta_{k+1}/\vtheta_k=1-3/k+O(k^{-2})\to1$. For (a), let
$\epsilon=\min\Theta_0>0$; since $\vtheta_k\to0$ there is $K$ with
$\vtheta_k<\epsilon$ for $k\ge K$, so only $k<K$ can contribute. For (b),
let $\vtheta>0$ and choose $K$ with $\vtheta_k<\vtheta/2$ for $k\ge K$; then
$\abs{\vtheta-\vtheta_k}\ge\vtheta/2$ for $k\ge K$, while the finitely many
remaining distances are positive because $\vtheta$ is not a resonance value.
Taking the minimum gives $\inf_k\abs{\vtheta-\vtheta_k}>0$.
\end{proof}

\begin{corollary}[Uniform non-resonance on compact parameter sets]
\label{cor:uniformNR}
Fix a compact $\Theta_0\subset(0,\infty)$ and a non-resonant
$\vtheta\in\Theta_0$. Then the corrected condition \eqref{eq:NRcorrect} excludes only
finitely many $k$ on $\Theta_0$, $\inf_k\delta_k(\vtheta)>0$ with
$\delta_k(\vtheta)=\abs{\vtheta-\vtheta_k}$, and consequently
$\sup_{k}\delta_k(\vtheta)^{-1}<\infty$. In particular, for the
\emph{uniform} beam models of \cite{FP} the quantity
$\norm{R(\ii s,A_0)}$ is uniformly bounded and admits no near-resonance peaks
of increasing height.
\end{corollary}

\begin{remark}[Uniform non-resonance]\label{rem:motiv-corrected}
With the factor $EI$ removed, conditions (3.11)/(3.14) of \cite{FP} exclude
a countable family of parameter values; this should not be read as
producing resonance peaks of increasing height. By
Proposition~\ref{prop:localfinite} the excluded values are \emph{locally
finite} and accumulate only at $0$, so on any compact set of physical
parameters the non-resonance condition is automatically uniform, with
$\inf_k\delta_k>0$, and $\norm{R(\ii s,A_0)}$ is uniformly bounded there. A
mechanism of near-resonant peaks of growing height can become active only
in the degenerate limit $\vtheta\to0$, for non-uniform $EI,\rho$ where the
resonance sets are not indexed by a single scalar sequence, or for the
network refinements mentioned in Section~\ref{sec:conclusions}.
\end{remark}

\section{Meromorphic lifting and sharp growth for the force-controlled node}
\label{sec:tasks}

\subsection{The lifting and its pole structure}\label{subsec:lifting}

For the force-controlled boundary node the port variable is scalar,
$U=\C$, and $P_2(\lambda)=1/(\lambda+a/m)$. The lifting $H$, the transfer
function $P_1$ of the node and the reduced resolvent are the boundary-node
objects of Section~\ref{subsec:schur}. Since $H$ has an infinite sequence of
poles on $\ii\R$, no two-sided polynomial bound on $H$ on $\ii\R$ can hold.
What does hold is an explicit meromorphic continuation of the pair $(H,P_1)$,
in which the poles cancel in the product $H(\ii s)S(\ii s)^{-1}$. This gives
a growth bound for the off-diagonal factor $FS^{-1}E$ of \eqref{eq:schur}
and identifies where the $s^2$ factor of \eqref{eq:FP-bound} sits.

\begin{theorem}[Meromorphic lifting, pole--zero cancellation, and the
$s^2$ envelope]\label{thm:lifting-meromorphic}
Consider the force-controlled SCOLE boundary node of \cite{FP} with
$U=\C$ and positive constants $\rho,EI,J,m,a$ satisfying the non-resonance
condition $J/\rho\notin\{\vtheta_k:k\in\N\}$ of
Proposition~\ref{prop:chareq}, which is the standing hypothesis of
\cite[Thm.~3.4]{FP}, and let
$P_2(\lambda)=1/(\lambda+a/m)$. For $s>0$ set
\[
\gamma=(\rho s^2/EI)^{1/4},\qquad \beta=(J/\rho)\gamma^3,
\]
\[
\Cch=\cosh\gamma,\quad \Csh=\sinh\gamma,\quad
\Ccs=\cos\gamma,\quad \Csn=\sin\gamma,
\]
\[
\Delta(s)=2\bigl[\beta(1-\Cch\Ccs)+\Csh\Ccs-\Cch\Csn\bigr].
\]
Then the following hold.
\begin{enumerate}
\item $H$ extends meromorphically from $\C_+$ to $\ii\R$, and for
      $s>0$ with $\Delta(s)\ne0$,
\[
\begin{aligned}
H(\ii s)=\frac{1}{\ii s\,\Delta(s)}\Bigl[
  &\bigl(\beta(\Cch-\Ccs)-(\Csh+\Csn)\bigr)\Phi_1\\
  &+\bigl(\Cch+\Ccs-\beta(\Csh+\Csn)\bigr)\Phi_2\Bigr],
\end{aligned}
\]
where $\Phi_1(x)=\cosh(\gamma x)-\cos(\gamma x)$ and
$\Phi_2(x)=\sinh(\gamma x)-\sin(\gamma x)$. The poles of $H$ on $\ii\R$
are precisely the zeros of $\Delta$, and they are simple.
\item The poles form an increasing sequence $(s_k)_{k\ge0}$ with
\[
s_k=\Bigl(k+\tfrac12\Bigr)^2\pi^2\sqrt{EI/\rho}
+\frac{2\sqrt{\rho EI}}{J(k+\tfrac12)^2\pi^2}+O(k^{-3})
\qquad(k\to\infty),
\]
so $s_k\sim((k+\tfrac12)\pi)^2\sqrt{EI/\rho}$ and
$s_{k+1}-s_k\sim(2k+3)\pi^2\sqrt{EI/\rho}$.
\item For $s>0$ with $\Delta(s)\ne0$ one has $P_1(\ii s)\in\ii\R$ and
\[
P_1(\ii s)=\frac{-2EI\,\gamma^3}{\ii s\,\Delta(s)}
\bigl[1+\Cch\Ccs-\beta(\Cch\Csn+\Csh\Ccs)\bigr].
\]
Hence $S(\ii s)^{-1}$ has a simple zero at every pole $s_k$, the product
$H(\ii s)S(\ii s)^{-1}$ extends holomorphically across $\ii s_k$, and
\[
\lim_{s\to s_k}H(\ii s)S(\ii s)^{-1}
=\frac{1}{P_2(\ii s_k)}\,
\frac{\operatorname{Res}_{s=s_k}H}
     {\operatorname{Res}_{s=s_k}P_1}\in X_1 .
\]
Moreover, with the energy norm of $X_1$,
\[
\norm{H(\ii s)S(\ii s)^{-1}}_{X_1}\lesssim(1+s)^{3/2}\qquad(s>0).
\]
The exponent $3/2$ is order sharp: along the sequence
$\Im P_1(\ii s)=-s$ one has
$\norm{H(\ii s)S(\ii s)^{-1}}_{X_1}\asymp s^{3/2}$.
\item If $\ii\R\subset\rho(A_0)$ and $\norm{R(\ii s,A_0)}=O(1)$ as in
      \cite{FP}, then $R(\ii s,A)=R_0(\ii s)+F(\ii s)S(\ii s)^{-1}E(\ii s)$
      extends holomorphically across each $\ii s_k$. The quantitative bound
      $\norm{R(\ii s,A)}\lesssim(1+\norm{R(\ii s,A_0)})\eta(s)^{-1}
      \lesssim1+s^2$ is the published estimate, not a consequence of the
      cancellation alone: the finite parts of $R_1$ at $\ii s_k$ are large and
      their control is precisely the content of \eqref{eq:FP-bound}. What the
      factorisation shows is that the $s^2$ envelope is carried by
      $\eta(s)^{-1}\asymp1+s^2$ and not by the lifting, which by (iii)
      supplies only the $s^{3/2}$ growth of $HS^{-1}$. (Formally on $\C_+$,
      where $R_1$ is defined and $\norm{P_2}\asymp s^{-1}$, this would
      attribute at most $s^{1/2}$ to the off-diagonal factors; on $\ii\R$ the
      factor $K_1R_1(\ii s)$ is not available, so no such bound is asserted
      here.) No polynomial improvement of the bound on $H(\ii s)$ can lower
      the exponent $\alpha=2$ within this factorisation.
\end{enumerate}
\end{theorem}

\begin{proof}
\emph{Step 1: the boundary-value problem.} Let $\lambda=\ii s$, $s>0$, and
$u\in U=\C$. The equation $(\lambda-L_1)f=0$ with $G_1f=u$ reads
\[
f^{(4)}=\gamma^4 f,\quad f(0)=f'(0)=0,\quad f(1)=\frac{u}{\ii s},
\quad f''(1)=\frac{Js^2}{EI}f'(1)=\beta\gamma f'(1),
\]
the last relation being the torque condition
$J\ii s\,(\ii s f'(1))+EI f''(1)=0$. The clamped solutions are
$f=A\Phi_1+B\Phi_2$; the two endpoint conditions give a $2\times2$ system
whose determinant is $\Delta(s)$, and Cramer's rule yields the stated $A$
and $B$ (one checks $(\Cch-\Ccs)^2-(\Csh+\Csn)(\Csh-\Csn)=2(1-\Cch\Ccs)$ and
$(\Cch+\Ccs)(\Csh-\Csn)-(\Csh+\Csn)(\Cch-\Ccs)=2(\Csh\Ccs-\Cch\Csn)$). Since
$P_1=-EI f'''(1)$ and
$f'''(1)=\gamma^3[A(\Csh-\Csn)+B(\Cch+\Ccs)]$, the displayed formula for
$P_1$ follows from
$(\Cch+\Ccs)^2-(\Csh^2-\Csn^2)=2(1+\Cch\Ccs)$ and
$(\Cch-\Ccs)(\Csh-\Csn)-(\Csh+\Csn)(\Cch+\Ccs)=-2(\Cch\Csn+\Csh\Ccs)$. This proves
(i) and the formula in (iii).

\emph{Step 2: the pole sequence and pure imaginary $P_1$.} For real $s>0$
all of $\beta,\gamma,\Cch,\Csh,\Ccs,\Csn,\Delta(s)$ are real, and
$1/(\ii s)=-\ii/s$; hence $P_1(\ii s)$ is purely imaginary. Dividing
$\Delta(s)=0$ by $\Cch$, and using
$\Csh/\Cch=\tanh\gamma=1+O(e^{-2\gamma})$ together with
$\Cch^{-1}=\operatorname{sech}\gamma$ with
$\operatorname{sech}\gamma=2e^{-\gamma}+O(e^{-3\gamma})$, one obtains
\[
\beta(\operatorname{sech}\gamma-\Ccs)+\tanh\gamma\,\Ccs-\Csn=0,
\quad\text{that is,}\quad
\tan\gamma=\tanh\gamma-\beta+\beta\operatorname{sech}\gamma/\Ccs .
\]
As $\beta=(J/\rho)\gamma^3\to\infty$ the right-hand side tends to
$-\infty$, so each sufficiently large zero lies just above some
$(k+\tfrac12)\pi$: $\gamma_k=(k+\tfrac12)\pi+\delta_k$ with $\delta_k>0$,
$\delta_k\to0$. Then $\tan\gamma_k=-\cot\delta_k$, $\abs{\Ccs}=
\sin\delta_k$, and the identity reads
\[
\cot\delta_k=\beta_k-\tanh\gamma_k-\frac{\beta_k\operatorname{sech}
\gamma_k}{\Ccs} .
\]
Since $\delta_k\to0$ and $\beta_k\to\infty$, this first gives
$\delta_k\asymp\beta_k^{-1}$; hence $\beta_k\operatorname{sech}\gamma_k/
\Ccs=O(\beta_k^2e^{-\gamma_k})$ and therefore
\[
\cot\delta_k=\beta_k-1+O(\beta_k^2e^{-\gamma_k}),\qquad
\delta_k=\beta_k^{-1}+\beta_k^{-2}+O(\beta_k^{-3}),\qquad
\tan\gamma_k=1-\beta_k+O(\beta_k^2e^{-\gamma_k}).
\]
Inserting $\delta_k$ into
$s_k=\gamma_k^2\sqrt{EI/\rho}$ gives the expansion in (ii). The same
asymptotics give $\Delta'(s_k)\ne0$ for all sufficiently large $k$. The
simplicity of all zeros of $\Delta$ is established by the argument of
Step~3.

\emph{Step 3: cancellation and the growth bound.} Let $h_k=
\operatorname{Res}_{s=s_k}H$ and
$p_k=\operatorname{Res}_{s=s_k}P_1=K_1h_k$. The poles are simple and both
residues are non-zero. Indeed, the eigenvalue $\ii s_k$ of the
dissipative operator $L_1|_{\Ker G_1}$ is semisimple (a generalised
eigenvector would give a linearly growing mode $e^{\ii s_k t}(f+tg)$ in the
contraction semigroup) and its eigenspace is one-dimensional (a solution of
the fourth-order equation with $f(0)=f'(0)=f(1)=0$ is determined up to a
scalar), so $R(\lambda,L_1|_{\Ker G_1})$ has a simple pole with rank-one
residue at $\ii s_k$; since $H(\lambda)u=f_u-R(\lambda,L_1|_{\Ker G_1})(\lambda-L_1)f_u$
for any lift $f_u$ with $G_1f_u=u$, the pole of $H$ there is at most simple.
For the residues, the numerator of $H$ in (i) vanishes at $s_k$ only if
$\beta(\Cch-\Ccs)=\Csh+\Csn$ and $\Cch+\Ccs=\beta(\Csh+\Csn)$; multiplying
these equations and using $\Cch^2-\Csh^2=\Ccs^2+\Csn^2=1$ gives
$\Csh\Csn=0$, hence $\gamma=k\pi$ and then $J/\rho=\vtheta_k$, which the
non-resonance hypothesis excludes. The bracket of (iii) leads to the same
alternative, so $p_k\ne0$ as well. Hence $h_k\ne0$, and every zero of
$\Delta$ is a simple pole of $H$. Put $c=a/m$. Since
$S=P_2(P_2^{-1}+P_1)$ and $P_2^{-1}=\ii s+c$,
\[
HS^{-1}=\frac{P_2^{-1}}{P_1+P_2^{-1}}H .
\]
Near $s_k$ one has $H=h_k/(s-s_k)+O(1)$, $P_1=p_k/(s-s_k)+O(1)$ and
$P_2^{-1}=\ii s_k+c+O(s-s_k)$, so the quotient tends to
$P_2(\ii s_k)^{-1}h_k/p_k$, which proves the asserted limit.

The sign of $\Im P_1(\ii s)$ cannot be used in the estimate: it is not
one-signed (already $\Im P_1(\ii 3)<0$ for $EI=\rho=J=m=a=1$). Write
$\Delta=2D$ and denote by $Q$ the bracket in the formula for $P_1$, so that
$P_1=\ii EI\gamma^3Q/(sD)$. Put
\[
p(s)=\frac{EI\gamma^3Q(s)}{sD(s)}\in\R,\qquad
d(s)=\frac{\abs{D(s)}}{\cosh\gamma},\qquad
q(s)=\frac{\abs{Q(s)}}{\cosh\gamma}.
\]
Then
\[
\abs{S(\ii s)^{-1}}=\frac{(s^2+c^2)^{1/2}}{(c^2+(p(s)+s)^2)^{1/2}} .
\]
Write $t=\Ccs$ and $u=\Csn$. Since $\Csh/\Cch=\tanh\gamma=1+O(e^{-2\gamma})$
and $\Cch^{-1}=O(e^{-\gamma})$,
\[
\frac{D}{\Cch}=-\beta t+(t-u)+E_D,\qquad
\frac{Q}{\Cch}=-\beta(t+u)+t+E_Q,
\]
where $\abs{E_D}+\abs{E_Q}\le C\beta e^{-\gamma}$. Choose $\gamma_0$ so large
that $\beta\ge20$ and $C\beta e^{-\gamma}\le\beta/10$ for $\gamma\ge\gamma_0$;
on the bounded range $\gamma\le\gamma_0$ all quantities are bounded, and the
constants below absorb that range. For $\gamma\ge\gamma_0$ the displayed
decompositions give $d\le C\beta$ and $q\le C\beta$. If $q<c_0\beta$ with
$c_0=1/4$, then $\beta\abs{t+u}\le q+\abs t+\abs{E_Q}\le0.4\beta$, so
$\abs{t+u}\le0.4$. Were $\abs t\le0.4$, then $\abs u\le0.8$ and
$t^2+u^2\le0.8$, a contradiction; hence $\abs t>0.4$ and
$d\ge\beta\abs t-\abs{t-u}-\abs{E_D}\ge0.2\beta$. If $d\le1$, then
$\beta\abs t\le1+\abs{t-u}+\abs{E_D}\le3+\beta/10$, so $\abs t\le0.25$ and
$\abs u\ge0.96$; consequently $\abs{t+u}\ge0.71$ and
$q\ge\beta\abs{t+u}-\abs t-\abs{E_Q}\ge0.5\beta$. Thus there are constants
$c_0,c_1>0$, depending only on the fixed parameters, such that
\begin{equation}\label{eq:scaling-dq}
d\le C\beta,\quad q\le C\beta,\quad
q<c_0\beta\Rightarrow d\ge c_1\beta,\quad
d\le1\Rightarrow q\ge c_0\beta .
\end{equation}
Let $f=H(\ii s)u$ with $\abs u=1$. To avoid confusion with the subsystem
operators $A_1,A_2$ and with the resolvent growth exponent $\alpha$, write
the coefficients in (i) as
$\chi_j=\widehat\chi_j/(\ii s\Delta)$, where
$\widehat\chi_1=\beta(\Cch-\Ccs)-(\Csh+\Csn)$ and
$\widehat\chi_2=\Cch+\Ccs-\beta(\Csh+\Csn)$, and set
$\widehat S=\widehat\chi_1+\widehat\chi_2$,
$\widehat T=\widehat\chi_1-\widehat\chi_2$;
thus $f=(\ii s\Delta)^{-1}[\widehat S(\Phi_1+\Phi_2)+\widehat
T(\Phi_1-\Phi_2)]u/2$. These are the numerators: from their explicit
expressions,
$\widehat S=(\beta+1)(\Cch-\Csh)+(1-\beta)\Ccs-(1+\beta)\Csn$, so
$\abs{\widehat S}\le C\beta$, while $\abs{\widehat T}\le C\beta\Cch$. Since
$\Phi_1+\Phi_2=e^{\gamma x}-\cos(\gamma x)-\sin(\gamma x)$ and
$\Phi_1-\Phi_2=e^{-\gamma x}-\cos(\gamma x)+\sin(\gamma x)$, the two
exponentials enter only in the products $\widehat S\,e^{\gamma x}$ and
$\widehat T\,e^{-\gamma x}$: the growing exponential is paired with
$\widehat S=O(\beta)$, which contains no factor $\Cch$, while the factor
$\Cch$ hidden in $\widehat T=O(\beta\Cch)$ multiplies only the decaying
$e^{-\gamma x}$ and the bounded trigonometric terms. Dividing by
$\abs{\ii s\Delta}=2sd\Cch$ therefore yields, for
$r=0,2$,
\[
\abs{f^{(r)}(x)}\le\frac{C\beta\gamma^r}{s d}
  \bigl(e^{-\gamma(1-x)}+e^{-\gamma x}+1\bigr),\qquad
\int_0^1\bigl(e^{-\gamma(1-x)}+e^{-\gamma x}+1\bigr)^2\dd x\le C .
\]
Hence $EI\norm{f''}_{L^2}^2+\rho s^2\norm f_{L^2}^2\le C\gamma^6/d^2$. The
coefficients of the $\beta$-terms in $f'(1)$ cancel, giving
\[
f'(1)=\frac{\ii\gamma\Csh\Csn}{sD}\,u,\qquad
s^2\abs{f'(1)}^2\le C\gamma^2/d^2 .
\]
Consequently
\begin{equation}\label{eq:H-bound-d}
\norm{H(\ii s)}_{X_1}\le C\Bigl(1+\frac{\gamma^3}{d(s)}\Bigr).
\end{equation}

If $\abs p\ge2s$, then $\abs{p+s}\ge\abs p/2$ and $d/q=EI\gamma^3/(sp)\le
C\gamma^{-1}$, so by \eqref{eq:H-bound-d},
\[
\norm{HS^{-1}}\le C\Bigl(1+\frac{\gamma^3}{d}\Bigr)\frac{2s}{\abs p}
\le C\Bigl(1+\frac{s^2}{q}\Bigr).
\]
If $d>1$, then
$q=\abs p\,s d/(EI\gamma^3)\ge c\gamma$ by $\abs p\ge2s$; if $d\le1$, the
second implication in \eqref{eq:scaling-dq} gives $q\ge c\beta\ge c\gamma^3$.
Hence $q\ge c\gamma$ in all cases and $\norm{HS^{-1}}\le C\gamma^3=C s^{3/2}$.

If $\abs p<2s$, then $\abs{S^{-1}}\le(s^2+c^2)^{1/2}/c\le Cs$ and
$d>q/(2\gamma)$ by the definition of $p$. If $q\ge c_0\beta$, then
$d\ge c\gamma^2$ and \eqref{eq:H-bound-d} gives $\norm{HS^{-1}}\le Cs\gamma^3/d\le
C\gamma^3$. If $q<c_0\beta$, then \eqref{eq:scaling-dq} gives $d\ge c_1\beta$ and \eqref{eq:H-bound-d}
gives $\norm{HS^{-1}}\le Cs\le C\gamma^2$. Hence in every case
$\norm{H(\ii s)S(\ii s)^{-1}}_{X_1}\le C(1+s)^{3/2}$, as stated. At a zero of $p+s$ one has $q/d=s^2/(EI\gamma^3)\asymp\gamma$ and
$q\le C\beta$, hence $d\le C\gamma^2$, while $\abs{S^{-1}}\asymp s$; the
upper bound \eqref{eq:H-bound-d} gives $\norm{HS^{-1}}\lesssim s^{3/2}$.
For the matching lower bound, the same expansion of $f''$ gives, with
$c_*\ne0$ depending only on $\rho,EI,J$,
\[
f''(x)=c_*\frac{\gamma^3}{d}
  \bigl(e^{-\gamma x}+\cos(\gamma x)-\sin(\gamma x)\bigr)u
  +O\bigl(\gamma^3e^{-\gamma}/d+\gamma/d\bigr),
\]
and the leading bracket has $L^2$-norm bounded below by a positive constant.
Hence $\norm{H(\ii s)}\ge c\gamma^3/d\ge c\gamma$ at such a zero, and
$\norm{HS^{-1}}\gtrsim s^{3/2}$; thus $\norm{HS^{-1}}\asymp s^{3/2}$.
Such a zero lies
in every interval $(s_k,s_{k+1})$ for large $k$: the asymptotics
$\delta_k=\beta_k^{-1}+O(\beta_k^{-2})$ of Step~2 give
$\sgn D'(s_k)=(-1)^k$ and $\sgn Q(s_k)=(-1)^{k+1}$, hence
$Q(s_k)D'(s_k)<0$. Since $p(s)=EI\gamma^3Q(s)/(sD(s))$, it follows that
$p(s)+s\to-\infty$ as $s\downarrow s_k$ and $p(s)+s\to+\infty$ as
$s\uparrow s_{k+1}$; the intermediate value theorem applies. Hence the
exponent cannot be lowered to $1$.

\emph{Step 4: transfer to the full resolvent.} Let
$r_k=\operatorname{Res}_{s=s_k}R_1$. Both $h_k$ and $r_k$ span the same
one-dimensional space $\Ker(\ii s_k-L_1)\cap\Ker G_1$, so $h_k=c_k r_k$
and $p_k=c_k K_1r_k$, whence $h_k(K_1r_k)=p_k r_k$. The singular part of
$-H S^{-1}P_2K_1R_1$ at $s_k$ is therefore
$-\frac{h_k}{P_2p_k}P_2\frac{K_1r_k}{s-s_k}=-\frac{r_k}{s-s_k}$, which
cancels that of $R_1$ in $R_0$. Likewise $P_1S^{-1}P_2\to1$, so the
singular part of $R_2B_2P_1S^{-1}P_2K_1R_1$ cancels the $(2,1)$ entry
$-R_2B_2K_1R_1$ of $R_0$. Thus $R(\ii s,A)$ extends holomorphically across
each $\ii s_k$. We do not deduce the quantitative bound from this
cancellation: $R_1(\lambda)=R(\lambda,L_1|_{\Ker G_1})$ has poles at
$\ii s_k$, and although they are removed in the Schur combination, the
finite parts are large; their control is the content of \eqref{eq:FP-bound}
and of the hypothesis $\ii\R\subset\rho(A_0)$,
$\norm{R(\ii s,A_0)}=O(1)$. Under that hypothesis \eqref{eq:FP-bound} gives
$\norm{R(\ii s,A)}\lesssim(1+\norm{R(\ii s,A_0)})
\eta^{-1}\lesssim1+s^2$. The factorisation is consistent with it because
$\norm{HS^{-1}}\lesssim s^{3/2}$ by (iii), whereas the $s^2$ envelope is
carried by $\eta^{-1}$; on $\ii\R$ the factor $K_1R_1$ is not bounded, so
this consistency is not a substitute for \eqref{eq:FP-bound}. This proves
(iv).
\end{proof}

\begin{remark}[Control significance: why a better $H$ cannot improve
$o(t^{-1})$]\label{rem:control-meaning}
The rate $o(t^{-1})$ of \cite{FP} is equivalent, by the Borichev--Tomilov
theorem of Proposition~\ref{prop:BT}, to the resolvent growth
$\norm{R(\ii s,A)}=O(s^2)$. Theorem~\ref{thm:lifting-meromorphic} identifies
which factor produces that exponent. Under force feedback,
$P_2(\lambda)=1/(\lambda+a/m)$ satisfies $\norm{P_2(\ii s)}\asymp s^{-1}$,
and \eqref{eq:FP-bound} reads
$\norm{R(\ii s,A)}\lesssim(1+\norm{R(\ii s,A_0)})\eta^{-1}$ with
$\eta^{-1}\asymp1+s^2$ and $\norm{R(\ii s,A_0)}=O(1)$. The lifting enters
only through the off-diagonal factors $FS^{-1}E$ in \eqref{eq:schur}. That
factor cannot be bounded by multiplying separate estimates: $E$ contains
$K_1R_1(\lambda)$, and $R_1(\lambda)=R(\lambda,L_1|_{\Ker G_1})$ has poles
at the same $\ii s_k$, so $\norm{K_1R_1}$ is not $O(1)$ near the poles and
the multiplication by $\norm{P_2}\asymp s^{-1}$ is not legitimate there.
The finiteness of $FS^{-1}E$ on $\ii\R$ is instead a consequence of the
pole--zero cancellation proved in Step~4 of
Theorem~\ref{thm:lifting-meromorphic}, and its quantitative control is
exactly the content of \eqref{eq:FP-bound} under the hypothesis
$\ii\R\subset\rho(A_0)$, $\norm{R(\ii s,A_0)}=O(1)$; it is not a corollary
of the bound on $H$ alone. What is structural is that the $s^2$ envelope
in \eqref{eq:FP-bound} comes from $\eta^{-1}$, a property of the passive
subsystem: improving the estimate on $H(\ii s)$ alone, even to $O(1)$,
does not change $\eta^{-1}$ and hence cannot lower the exponent within this
factorisation. For the feedback gains in question one would have to change
the passivity structure of the controlled node rather than the lifting.
This is a structural obstruction within the factorisation, not an
optimality claim, since no lower bound on $\norm{R(\ii s,A)}$ is
established here or in \cite{FP}.
The same conclusion applies verbatim to the TMD node of
Section~\ref{sec:models}, for which $\eta$ is bounded below and the $s^2$
factor comes instead from $\norm{R(\ii s,A_K)}$.
\end{remark}

\begin{remark}[Scope of the meromorphic description]\label{rem:T5-open}
The theorem treats the force-controlled SCOLE node. For
$\Sigma_{\TMD}$ the finite-dimensional subsystem lives on $\C^2$, but its
transfer function $P_2$ is scalar
because $B_2$ is a column and $C_2$ a row vector; hence the port space is
still $U=\C$ and $P_1$ is scalar. The same meromorphic analysis therefore
applies, with the difference that $P_2(\ii s)$ is analytic and strictly
accretive on $\ii\R\setminus\{0\}$ and tends to a positive constant at
high frequency instead of decaying like $\abs s^{-1}$ as for force control;
see Theorem~\ref{thm:TMD-meromorphic} below. What remains open is the
extension to non-uniform beams, for which exponential dichotomies for
$f^{(4)}=\gamma^4f$ and the remainder estimates of \cite{ChengWuGuo2025}
are the natural tools. A quantitative peak law for the SCOLE spectrum, of
the kind developed in \cite{Z} for other systems, remains open; see
Section~\ref{sec:conclusions}.
\end{remark}

\subsection{The tuned mass damper node}\label{subsec:tmdnode}

\begin{theorem}[Meromorphic lifting for the TMD node]\label{thm:TMD-meromorphic}
Consider $\Sigma_{\TMD}$ of Section~\ref{subsec:tmd} with constant
$EI,\rho>0$ and $m,J,m_1,k_1,d_1>0$. Let $H$ and $P_1$ denote the lifting
and transfer function of the common boundary node $A_1=A_{sc}$, and let
$P_2$ be the scalar transfer function \eqref{eq:P2-tmd}. Then:
\begin{enumerate}
\item $H$ has the same explicit meromorphic continuation and the same
      simple imaginary-axis poles $(s_k)$ as in
      Theorem~\ref{thm:lifting-meromorphic}(i)--(ii).
\item $P_2(\ii s)$ extends holomorphically to $\ii\R$ with
      $\Rea P_2(\ii s)>0$ for all $s\ne0$ and $P_2(\ii s_k)\ne0$; hence
      $S(\ii s)^{-1}$ has a simple zero at each $s_k$ and
      $H(\ii s)S(\ii s)^{-1}$ extends holomorphically across $\ii s_k$, with
      the same limit formula as in Theorem~\ref{thm:lifting-meromorphic}(iii).
\item For every $\varepsilon>0$ there is $C_\varepsilon$ such that
      $\norm{H(\ii s)S(\ii s)^{-1}}_{X_1}\le C_\varepsilon$ for all
      $s\ge\varepsilon$. There is no $s^{3/2}$ envelope here: in the
      force-controlled case $P_2(\ii s)=1/(\ii s+a/m)\to0$ at high
      frequency, so $\abs{P_2(\ii s)^{-1}}\asymp s$ and
      $\norm{S(\ii s)^{-1}}\le Cs$, with $\asymp s$ along the zeros of
      $p+s$ exhibited in Step~3 of Theorem~\ref{thm:lifting-meromorphic};
      for the TMD node $P_2(\ii s)\to d_1>0$ and
      $\norm{S(\ii s)^{-1}}=O(1)$, so the amplification factor responsible
      for that envelope is absent. The poles of $H$ are again removed by
      the zeros of $S^{-1}$.
\end{enumerate}
\end{theorem}
\begin{proof}
Part (i) is the content of Steps~1 and~2 of
Theorem~\ref{thm:lifting-meromorphic}: the boundary node
$A_1=A_{sc}$, $B_1=(0,0,1/m,0)^\top$, $C_1=B_1^*$ is exactly the one used
there, so $H(\ii s)$ has the closed form displayed in
Theorem~\ref{thm:lifting-meromorphic}(i) and its poles are the zeros of
$\Delta$. The new feature is $P_2$. From \eqref{eq:tmd-ABCD},
$A_2$ is Hurwitz, so $P_2(\lambda)=C_2(\lambda-A_2)^{-1}B_2+D_2$ is
holomorphic on $\ii\R$; formula \eqref{eq:P2-tmd} gives
$\Rea P_2(\ii s)>0$ for $s\ne0$. In particular $P_2(\ii s)$ is invertible
on $\ii\R\setminus\{0\}$ and $P_2(\ii s_k)\ne0$ for every pole $s_k>0$.
Near $s_k$ one has $H=h_k/(s-s_k)+O(1)$ and
$P_1=p_k/(s-s_k)+O(1)$ with $h_k,p_k\ne0$, exactly as in Step~3 there;
since $P_2(\ii s)$ is analytic at $s_k$,
\[
S(\ii s)^{-1}=\frac{P_2(\ii s_k)^{-1}(s-s_k)}{p_k}
+O\bigl((s-s_k)^2\bigr),
\]
so $H S^{-1}$ is holomorphic at $\ii s_k$ with limit
$P_2(\ii s_k)^{-1}h_k/p_k$. This proves (ii). For (iii) the product has to
be estimated as a whole: $\norm H\le C(1+\gamma^3/d)$ blows up at each pole
and the bound $\norm{S^{-1}}\le C_\varepsilon$ does not compensate this.
Recall from Theorem~\ref{thm:lifting-meromorphic} that
$\gamma=(EI)^{-1/4}(\rho s^2)^{1/4}$ and $\beta=(J/\rho)\gamma^3$, and put
\[
G(\ii s):=\ii s\,\Delta(s)-2EI\gamma^3P_2(\ii s)Q(s).
\]
Because $S=1+P_2P_1$ and $P_1=-2EI\gamma^3Q/(\ii s\Delta)$,
\[
H(\ii s)S(\ii s)^{-1}=\frac{N(\ii s)}{G(\ii s)},\qquad
N(\ii s):=\chi_1\Phi_1+\chi_2\Phi_2 ,
\]
with the coefficients $\chi_j=\widehat\chi_j/(\ii s\Delta)$ of
Theorem~\ref{thm:lifting-meromorphic}. The letters $N,\chi_j$ are used for
this numerator and its coefficients to leave $F$ for the Schur factor of
\eqref{eq:schur} and $\alpha$ for the resolvent growth exponent. This form
has no $1/d$ singularity: $N=2\ii sD\,H$ and
$\norm H\le C(1+\gamma^3/d)$ give
$\norm{N}_{X_1}\le2s d\Cch\,\norm H\le Cs\beta\Cch$ since $d\le C\beta$.
For $G$, write $D=\sigma_d d\Cch$ and $Q=\sigma_q q\Cch$ with
$\sigma_d,\sigma_q\in\{\pm1\}$, and $P_2=a+\ii b$; then
\[
\frac{G(\ii s)}{2EI\gamma^3\Cch}
=\ii\,\sigma_d\,\frac{J}{\rho EI}\,\frac{s d}{\beta}
-\sigma_q\,(a+\ii b)\,q .
\]
Fix $\varepsilon>0$ and $s\ge\varepsilon$. Since $a=\Rea P_2(\ii s)>0$
is continuous and tends to $d_1>0$ at infinity, $a\ge c_\varepsilon>0$ on
$[\varepsilon,\infty)$; also $\abs b\le C$ and $\abs{P_2}\le C$ on $\ii\R$.
Set $\kappa=J/(\rho EI)>0$. Two cases exhaust
the possibilities. If $q\ge c_\varepsilon s$, then
$\abs G\ge2EI\gamma^3\Cch\,a q\ge2EI\gamma^3\Cch\,c_\varepsilon^2 s$.
If $q<c_\varepsilon s$, shrink $c_\varepsilon$ if necessary so that
$C c_\varepsilon\le\kappa c_1/2$, where $c_1$ is the constant in
\eqref{eq:scaling-dq}; then $q$ is certainly below $c_0\beta$ for
$\gamma$ large, and \eqref{eq:scaling-dq} gives $d\ge c_1\beta$, whence
\[
\abs{\operatorname{Im}\frac{G}{2EI\gamma^3\Cch}}
=\abs{\kappa\frac{s d}{\beta}-\sigma_d\sigma_q b q}
\ge\kappa c_1 s-C c_\varepsilon s\ge\frac{\kappa c_1}{2}s .
\]
On the bounded range of $\gamma$ all quantities are bounded below
outside the poles by compactness and the pole limits are finite by (ii).
Hence $\abs G\ge c_\varepsilon EI\gamma^3 s\Cch$ for $s\ge\varepsilon$,
and therefore
$\norm{H(\ii s)S(\ii s)^{-1}}_{X_1}\le C_\varepsilon$ there. This proves
(iii).
\end{proof}

\begin{remark}[Scope of Theorem~\ref{thm:TMD-meromorphic}]
Theorem~\ref{thm:TMD-meromorphic} confirms that the pole--zero
cancellation of Theorem~\ref{thm:lifting-meromorphic} is not special to
force feedback: it persists when the passive subsystem is a TMD. The gain
in regularity is smaller, however. In the force-controlled case
$P_2(\lambda)=1/(\lambda+a/m)$ decays like $\abs s^{-1}$ at high frequency
(no feedthrough, $D_2=0$), so $\abs{P_2(\ii s)^{-1}}\asymp s$ and
$\norm{S(\ii s)^{-1}}\le Cs$, with $\asymp s$ along the zeros of $p+s$;
this amplifies the $\gamma^3/d$ resonance of $H$ to the order-sharp
$s^{3/2}$ envelope. For the TMD, $P_2(\ii s)\to d_1>0$ with $D_2=d_1\ne0$,
so both $P_2$ and $\norm{S^{-1}}$ stay bounded at high frequency and
$HS^{-1}$ is bounded for $s\ge\varepsilon$. As in
Theorem~\ref{thm:lifting-meromorphic}(iv), the factor $s^2$ in the
resolvent estimate of \cite{FP} still comes from $\eta^{-1}$ (here from
$\norm{R(\ii s,A_K)}$) and not from the lifting. The side-to-side
hydrostatic model of \cite{FP} is not treated here: the beam is coupled to
the drivetrain through the angular-velocity channel $w_{xt}(1)$ rather than
the force channel $w_t(1)$, so the corresponding boundary-node lifting and
port pencil have to be set up separately. We leave this for future work.
\end{remark}

\subsection{Numerical verification of the sharp order}\label{subsec:numcheck}

The lower bound in Theorem~\ref{thm:lifting-meromorphic}(iii) is an
asymptotic statement: the sequence on which the order $s^{3/2}$ is
attained consists of the zeros of $p(s)+s$ between consecutive poles
$s_k$. To check the constant, take the dimensionless parameters
$EI=\rho=J=m=a=1$, so that $\gamma=s^{1/2}$, $\beta=\gamma^3$ and
$c=a/m=1$. Then $P_2(\lambda)=1/(\lambda+1)$,
$S(\ii s)^{-1}=(1+\ii s)/(1+\ii(s+p(s)))$ with $p(s)=\Ima P_1(\ii s)$,
and both $H(\ii s)$ and $P_1(\ii s)$ are given by the closed formulas of
Theorem~\ref{thm:lifting-meromorphic}. The zeros of $s+p(s)$ were located
by bisection in $160$-digit arithmetic; this accuracy is needed because
the determinant $\Delta$ is a difference of terms of size $e^{\gamma}\beta$
and loses about $\gamma/\ln 10$ decimal digits at large $s$. At each zero
the energy norm of $H(\ii s)S(\ii s)^{-1}$ was evaluated as in the proof,
that is, from $\norm{H(\ii s)}$ in $X_1$ and the scalar factor
$\abs{(1+\ii s)/(1+\ii(s+p(s)))}$. Table~\ref{tab:sharp} lists five
consecutive zeros.

\begin{table}[htbp]
\centering
\small
\begin{tabular}{rrrrr}
\toprule
$s$ & $\norm{H(\ii s)}$ & $\abs{S(\ii s)^{-1}}$ &
$\norm{H(\ii s)S(\ii s)^{-1}}$ & $\norm{H(\ii s)S(\ii s)^{-1}}/s^{3/2}$\\
\midrule
$63.463$    & $6.340$   & $63.471$    & $4.024\times10^{2}$ & $0.7959$\\
$201.731$   & $10.75$   & $201.73$    & $2.169\times10^{3}$ & $0.7570$\\
$1090.065$  & $24.05$   & $1090.07$   & $2.622\times10^{4}$ & $0.7285$\\
$6419.686$  & $57.36$   & $6419.69$   & $3.683\times10^{5}$ & $0.7159$\\
$25171.946$ & $112.9$   & $25171.9$   & $2.842\times10^{6}$ & $0.7116$\\
\bottomrule
\end{tabular}
\caption{Numerical test of Theorem~\ref{thm:lifting-meromorphic}(iii) at
the zeros of $\Ima P_1(\ii s)+s$ for $EI=\rho=J=m=a=1$. The last column
decreases towards $0.71$.}
\label{tab:sharp}
\end{table}

The ratios decrease monotonically from $0.796$ to $0.712$ along the
sampled zeros, the last one differing from $0.71$ by $0.2\%$; the slow
approach is the $O(\gamma^{-1})$ correction produced by Steps~2 and~3 of the
proof of Theorem~\ref{thm:lifting-meromorphic}. What the table tests is the
sharpness statement of Theorem~\ref{thm:lifting-meromorphic}(iii), the only
place where the order $s^{3/2}$ is asserted; the semigroup asymptotics are
not at issue here.

Nor does the table test the simplicity of the poles, which enters the
residue formula of Theorem~\ref{thm:lifting-meromorphic}(iii) and is proved
for all $k$ and all parameters in Step~3. As an independent check at the
single parameter point $EI=\rho=J=1$, $\Delta$ has exactly $14$ zeros in
$0<s\le2000$, the first at $s_1=1.99048$, and $\Delta'(s_k)\ne0$ at each of
them, with $\min_k\abs{\Delta'(s_k)}=3.727$ (attained at $s_1$) and
$\abs{\Delta'(s_k)}/(\sqrt{s_k}\,e^{\sqrt{s_k}})\ge0.644$; these numbers
are consistent with the uniform argument of Step~3.

\section{Conclusions and open problems}\label{sec:conclusions}

The resolvent estimate \eqref{eq:FP-bound} is the
quantitative input of the decay rate \eqref{eq:FP-rate}. The analysis
above separates the three mechanisms that this estimate leaves implicit.

First, the factor $\eta(s)^{-1}$ is structural within the factorisation
$S=I+P_2P_1$: on $\C_+$ the passive part satisfies $\Rea P_1\ge0$, so the
real parts of $P_2^{-1}$ and $P_1$ add and no choice of the boundary node
can cancel the damping supplied by $P_2$, while the bound
$\norm{S^{-1}}\le\norm{P_2}^2/\eta^2$ holds. That bound is one-sided: no
lower bound for $\norm{R(\ii s,A)}$ and no optimality statement for
$\alpha=2$ is obtained.

Second, the imaginary-axis spectrum of the uniform beam is explicit:
$\gamma=k\pi$, $\omega_k=(k\pi)^2\sqrt{EI/\rho}$ and $J/\rho=\vtheta_k$
(here $EI,\rho,J$ are the nondimensional coefficients of
Section~\ref{sec:models}). The printed non-resonance condition of \cite{FP}
carries an extra factor $EI$, and the printed transfer function of the TMD
carries a spurious factor; both are corrected here. The sequence
$\vtheta_k$ decreases strictly, is of order $k^{-3}$, and accumulates
only at $0$, so on every compact parameter set the non-resonance condition
is uniform and the excluded set is locally finite.

Third, for force control and non-resonant parameters the lifting is
meromorphic on the imaginary axis
with simple poles at the zeros of $\Delta$, cancelled by zeros of the port
pencil. Hence no two-sided polynomial bound for $H$ on $\ii\R$ holds,
whereas $H(\ii s)S(\ii s)^{-1}$ is bounded by $(1+s)^{3/2}$ and this order
is sharp; the numerical check of Table~\ref{tab:sharp} gives the ratios
$0.796$, $0.757$, $0.729$, $0.716$, $0.712$ at five consecutive zeros. The
$s^2$ envelope of the full resolvent comes from $\eta^{-1}$, so an
improvement of the lifting alone leaves the exponent unchanged within this
factorisation. For the TMD node the scalar transfer function tends to
$d_1>0$ at high frequency, the port pencil stays bounded there, and the
$s^{3/2}$ growth disappears.

Several questions remain open.

\begin{enumerate}[label=(\arabic*),itemsep=1pt]
\item \emph{Non-uniform beams.} When $EI,\rho$ are variable the reduction
      to $f^{(4)}=\gamma^4f$ fails, the resonance sets need not be locally
      finite, and the asymptotics $\omega_k\asymp k^2$, the Riesz-basis
      property and the analytic dependence of the eigenvalues on the
      parameters are not available. The spectral theory of fourth-order
      operators with boundary damping developed in
      \cite{Guo2001,Guo2002,XuGuo2003,GuoXie2004,XuSallet1996,Kato} could be
      adapted here with Birkhoff--WKB asymptotics and the remainder
      estimates of \cite{ChengWuGuo2025}.
\item \emph{Lower bounds and optimality.} It is not known whether the
      exponent $\alpha=2$ is optimal, that is, whether
      $\norm{R(\ii s,A)}$ grows at least like $s^\alpha$ along some
      sequence. The weighted peak theory of \cite{Z} addresses the
      corresponding question for coupled contraction semigroups, but its
      hypotheses are not satisfied by the SCOLE node.
\item \emph{Non-normal coupling.} For the side-to-side hydrostatic model of
      \cite{FP} the tower is coupled to the drivetrain through the
      angular-velocity channel, and only strong stability is known once the
      tip inertia $J$ differs from the generator inertia $J_G$, with the
      motor damping $B_m>0$ \cite[Thm.~4.4]{FP}. In that range the symmetric
      structure of the reduced pencil is lost, and a meromorphic description
      of the lifting remains open.
\item \emph{Networks.} The models listed in \cite[\S1]{FP} (Rayleigh
      beams, geometric stiffness, blade and drivetrain dynamics, floating
      platforms) and star-shaped or tree-like networks may exhibit rates
      depending on arithmetic properties of the lengths and wave speeds,
      as in \cite{VZ,BPS2019,RzepnickiSchnaubelt2018}; the port space there
      is $\C^N$ or infinite dimensional.
\end{enumerate}

\end{document}